\documentclass[12pt]{article}
\usepackage[small,compact]{titlesec}
\usepackage{amsmath,amssymb,amsfonts,setspace}
\usepackage{graphicx,caption,epsfig,epsfig,wrapfig}
\usepackage{caption}
\usepackage[caption=false]{subfig}
\usepackage{float}
\usepackage{url,color,verbatim,algorithmicx,xcolor}
\usepackage[noend]{algpseudocode}
\usepackage[ruled,boxed]{algorithm} % {algorithm}% [ruled]{algorithm}  % algorithm;

\usepackage{enumitem}
\usepackage{booktabs}  % for \toprule
\usepackage[sort,compress]{cite}
\usepackage[scaled]{helvet}
\usepackage[T1]{fontenc}
\usepackage[bookmarks=true, bookmarksnumbered=true, colorlinks=true,   pdfstartview=FitV,
linkcolor=blue, citecolor=blue, urlcolor=blue]{hyperref}
\usepackage{cleveref}
\usepackage[english]{babel}  % to include both US and UK English, and proper hyphenation
\usepackage{multirow}
\usepackage{tikz-cd}  % plot diagram
\usepackage{arydshln}
\usepackage[sort,compress]{cite}
\usepackage[normalem]{ulem}%for \sout (strikeout)
\usepackage{mathtools}% for \mathsout
\newcommand{\mathsout}[1]% will draw line through middle of #1
{\bgroup\mathchoice
  {\sbox0{$\displaystyle{#1}$}%
    \usebox0\hspace{-\wd0}%
    \rule[0.5\ht0-0.5\dp0-.5pt]{\wd0}{1pt}}%
  {\sbox0{$\textstyle{#1}$}%
    \usebox0\hspace{-\wd0}%
    \rule[0.5\ht0-0.5\dp0-.5pt]{\wd0}{1pt}}%
  {\sbox0{$\scriptstyle{#1}$}%
    \usebox0\hspace{-\wd0}%
    \rule[0.5\ht0-0.5\dp0-.5pt]{\wd0}{1pt}}%
  {\sbox0{$\scriptscriptstyle{#1}$}%
    \usebox0\hspace{-\wd0}%
    \rule[0.5\ht0-0.5\dp0-.5pt]{\wd0}{1pt}}%
\egroup}
\usepackage{enumitem}
\setlist[itemize]{
  itemsep=0pt,   
  parsep=0pt,     
  topsep=0pt,    
}

\let\oldthebibliography\thebibliography
\renewcommand\thebibliography[1]{
  \oldthebibliography{#1}
  \setlength{\itemsep}{3pt}
  \setlength{\parskip}{1pt}
}

\def\bf{\mathbf{f}}

  \def\bc{\mathbf{c}}
\def\bB{\mathbf{B}}

\def\bv{\mathbf{v}}
\def\bG{\mathbf{G}}

\def\bg{\mathbf{g}}

\def\brho{\boldsymbol{\rho}}
\def\bxi{\boldsymbol{\xi}}
\def\bSigma{\boldsymbol{\Sigma}}
\newcommand{\bphi}{\boldsymbol{\phi}}
\newcommand{\bPhi}{\boldsymbol{\Phi}}

\newcommand{\bLambda}{\boldsymbol{\Lambda}}
\newcommand{\bepsilon}{\boldsymbol{\epsilon}}
\newcommand{\bdelta}{\boldsymbol{\delta}}
\newcommand{\btheta}{\boldsymbol{\theta}}

\def\R{\mathbb{R}}                            
\def\P{\mathbb{P}}

\newcommand{\Ebracket}[1]{\mathbb{E}\left[{#1}\right]}
\def\E{\mathbb{E}}
\newcommand{\Var}{\operatorname{Var}}

\newcommand{\norm}[1]{\left\|#1\right\|}
\newcommand{\innerp}[1]{\langle{#1}\rangle}

\newcommand{\mathspan}[1]{ \mathrm{span}\left\{ {#1} \right\} }

\newcommand{\argmin}[1]{\underset{#1}{\operatorname{arg}\operatorname{min}}\;}

\def\calE{\mathcal{E}}
\def\calF{\mathcal{F}}
\def\Gbar{ {\overline{G}} }

\def\LGbar{ {\mathcal{L}_{\overline{G}}}  }

\def\calS{\mathcal{S}}

\def\calX{\mathcal{X}}
\def\spaceX{\mathbb{X}}
\def\spaceY{\mathbb{Y}}
 
\newcommand{\beqa}{\begin{eqnarray}}
\newcommand{\eeqa}{\end{eqnarray}}
\newcommand{\beqas}{\begin{eqnarray*}}
\newcommand{\eeqas}{\end{eqnarray*}}
\newcommand{\beq}{\begin{equation}}
\newcommand{\eeq}{\end{equation}}
\newcommand{\beqs}{\begin{equation*}}
\newcommand{\eeqs}{\end{equation*}}
\newcommand{\one}{{\rm{\mathbf{1}}}}
\newtheorem{theorem}{Theorem}

\newtheorem{assumption}[theorem]{Assumption}

\newtheorem{definition}[theorem]{Definition}
\newtheorem{example}[theorem]{Example}
\newtheorem{lemma}[theorem]{Lemma}

\newtheorem{remark}[theorem]{Remark}
\newenvironment{proof}[1][Proof]{\noindent\textbf{#1.} }{\ \rule{0.5em}{0.5em}}

\numberwithin{equation}{section}
\numberwithin{theorem}{section}

\usepackage{xcolor}
\definecolor{darkmagenta}{rgb}{0.55, 0.0, 0.55}
\colorlet{colorYO}{darkmagenta}

\title{A divide-and-conquer method for \\ learning convolution kernels in operators}
\author{
Haibo Li 
\thanks{School of Mathematics and Statistics \& Hubei Key Laboratory of Engineering Modeling and Scientific Computing, Huazhong University of Science and Technology, Wuhan 430074, China. \href{mailto:haibolee1729@gmail.com}{haibolee1729@gmail.com}
} \ , \  
Fei Lu
\thanks{Department of Mathematics, Johns Hopkins University, Baltimore, USA. 
\href{mailto:feilu@math.jhu.edu}{feilu@math.jhu.edu}
}
\ and \
Sichong Zhang
\thanks{
Department of Applied Mathematics and Statistics, Johns Hopkins University, Baltimore, MD, USA.
Present address: School of Data Science, The Chinese University of Hong Kong, Shenzhen, Shenzhen, China.
\href{mailto:sichongzhang@cuhk.edu.cn}{sichongzhang@cuhk.edu.cn}.
}
}

\begin{document}

\date{}
\maketitle
\vspace{-2em}

\begin{abstract} 
   Learning convolution kernels in operators arises in a wide range of applications, where two major challenges are the ill-posedness of the inverse problem and the computational cost of large-scale datasets. A data-adaptive reproducing kernel Hilbert space (DA-RKHS) regularization method was proposed recently to address the ill-posedness without manual kernel selection, but remains computationally demanding for large-scale datasets. This work addresses this challenge by adapting the divide-and-conquer method with the DA-RKHS regularization, in which the full dataset is partitioned into subsets and the global estimator is obtained by averaging the local Tikhonov estimators computed on each subset. We prove minimax convergence rates in sample size under polynomial and exponential spectral decay and source conditions, with theoretically prescribed regularization and sufficiently slow growth in the number of partitions. For implementation, we develop a divide-and-conquer generalized cross-validation (dGCV) method for selecting the regularization parameter. Numerical experiments 
   on discretized models attain the reference convergence rates suggested by the theory, and illustrate how partitioning affects accuracy. 
\end{abstract}

\setcounter{tocdepth}{1} % up to section level 2
\tableofcontents % up to section level 2 

%%%%%%%%%%%%%%%%%%%%%%%%%%%%%%
%%%%%%%%  ====== section =======  %%%%%%%%
%%%%%%%%%%%%%%%%%%%%%%%%%%%%%%
\section{Introduction}
Kernel functions play a fundamental role in defining operators between function spaces, enabling the representation of nonlocal or long-range interactions between variables. Such kernel-based operators permeate diverse fields: they describe nonlocal diffusion and peridynamic mechanics in partial differential equations (PDEs) \cite{benson2000application,silling2007peridynamic,du2012analysis,you2022_Datadriven,d2020numerical,katiyar2020general,carrillo2019aggregation,chen2018heat}, govern anomalous transport in fractional diffusion and Lévy processes \cite{applebaum09,duan2015introduction}, and underpin advanced image-processing techniques \cite{buades2010image,lou2010image}. More recently, they have become central in operator-learning frameworks for scientific machine learning, including DeepONets \cite{lu2019deeponet}, Fourier neural operators \cite{li2020fourier,kovachki2023neural}, nonlocal neural networks \cite{wang2018non,anandkumar2020neural}, and kernel methods \cite{chen2021solving,owhadi2019kernel,darcy2025learning}. Motivated by these applications, a natural and fundamental inverse problem is to recover the unknown kernel function from input-output data. We focus on the case where the operator depends linearly on the kernel and is expressed as a convolution against a known function determined by the input.

%%%%%%%%%%%%%%%%%%%%%%%%%%%%%%
\subsection{Problem statement}
We study the problem of estimating a convolution kernel $\phi: \mathcal{S} \to \R$ in the operator $R_\phi: \spaceX \to \spaceY$ of the form
\begin{equation}\label{eq:R_phi_g}
R_\phi[u](x) = \int_{\mathcal{S}} \phi(s)\,g[u](x,s)\,ds, \quad x \in \mathcal{X},
\end{equation}
based on discrete and noisy input-output pairs
\begin{equation}\label{eq:data}
\mathcal{D} = \{(u_k, f_k(x_j^k)) : \;1 \le k \le n_0,\;  1 \le j \le J\}.
\end{equation}
Here, $\spaceX$ and $\spaceY$ are problem-specific function spaces, the functional $g$ is given, $\calS\subset\R^d$ is a compact set, and the input-output pairs $\{u_k,f_k\}_{k=1}^{n_0}$ satisfy 
\[
f_k(x_j^k) = R_\phi[u_k](x_j^k) + \epsilon_{k,j}, \quad
\epsilon_{k,j} \stackrel{\text{i.i.d.}}{\sim} \mathcal{N}(0,J\sigma^2), 
\]
where the triples $\bigl(u_k, \{x_j^k\}_{j=1}^J, \{\epsilon_{k,j}\}_{j=1}^J\bigr)_{k=1}^{n_0}$ are i.i.d.\ with mutually independent components. The mesh points $\{x_j^k\}_{j=1}^{J}$ can be either a fixed uniform mesh or randomly distributed in $\calX$.

%%%%%%%%%%%%%%%%%%%%%%%%%%%%%%
% \subsection{Illustrative Examples}
Such deconvolution-type problems arise in a wide range of applications, and we present three representative examples. 

\begin{example}[Integral operator]\label{example:IntOpt}
Estimate $\phi:\mathcal{S}\to\mathbb{R}$ in the integral operator
\[
R_\phi[u](x) = \int_{[-1,2]} \phi(x-y)\,u(y)\,dy
= \int_{[0,1]} \phi(s)\,u(x-s)\,ds
\]
with input space $\spaceX=C([-1,2])$.  In the form \eqref{eq:R_phi_g}, the functional is $g[u](x,s) = u(x-s)$ for $(x,s)\in\mathcal{X}\times\mathcal{S}$. 
The input $u_k$ is a sample of the stochastic process
\[
u(y) = \sum_{n=1}^{\infty} \bigl(A_n\cos(2\pi n y) + B_n\sin(2\pi n y)\bigr),
\]
where the coefficients $A_n, B_n$ are random variables.  
\end{example}

\begin{example}[Nonlocal operator]\label{example:nonlocal}
Estimate $\phi:\mathcal{S}\to\mathbb{R}$ in the nonlocal operator:
$$
R_\phi[u](x) = \int_{|x'|\le 1} \phi(|x'|)\bigl(u(x+x')-u(x)\bigr)\,dx'
= \int_{[0,1]} \phi(s)\,g[u](x,s) \,ds,
$$
with input space $\spaceX=C^1([-1,2])$ and 
$g[u](x,s) = u(x+s)+u(x-s)-2u(x)$. 
We use the same input $u_k$ as the first example.
This operator arises in peridynamics {\rm \cite{LAY22,you2022_Datadriven}} and L\'evy models {\rm \cite{applebaum09,Yang2026levy}}. 
\end{example}

\begin{example}[Aggregation operator]\label{example:aggregation}
Consider the \emph{aggregation operator} $R_\phi[u] = \nabla\cdot(u\nabla\Phi*u)$  in the mean-field equation $\partial_t u = \nu \Delta u + \nabla\cdot(u\nabla\Phi*u)$ for interacting particle systems {\rm \cite{carrillo2019aggregation,lang2023identifiability}}. Let $\Phi$ be a radial potential supported on $\mathcal{S}$ and set $\phi=\Phi'$. For $u\in \spaceX = C^1([-1,2])$, one has
$$
R_\phi[u](x) = \int_{\mathbb{R}} \phi(|x'|)\frac{x'}{|x'|}\,\partial_x\bigl[u(x-x')u(x)\bigr] \,\, dx'
= \int_{\mathcal{S}} \phi(s)g[u](x,s)
\,ds 
$$
with $g[u](x,s) = \partial_x[ u(x-s)u(x)] - \partial_x[ u(x+s)u(x)]$. We consider  input functions $u$ to be random probability density functions in {\rm \cref{sec:numer-setup}}. 
\end{example}

%-------------------------------------------------------------------
\subsection{Challenges and related work}
\paragraph{Regularization for learning convolution kernels.} 
Regularization is necessary for learning convolution kernels from noisy data since the inverse problem is ill-posed. Common choices of regularization include Sobolev norms, total variation and $L^1$ norms \cite{tihonov1963solution,rudin1992nonlinear,tibshirani1996_RegressionShrinkage}, and particularly the RKHS norms that are widely used in kernel methods \cite{wahba1990spline,scholkopf2002learning,bauer2007regularization,CZ07book, darcy2025learning,chen2021solving,harlim2020kernel}. To avoid heuristic reproducing kernel selection and hyperparameter tuning in RKHS regularization, a data-adaptive RKHS (DA-RKHS) regularization method was proposed in \cite{LLA22, LuOu25adaptive, chada2022data} for learning convolution kernels, in which the reproducing kernel is automatically induced by the convolution operator and the observational data. While both DA-RKHS Tikhonov and iterative regularization algorithms are developed \cite{LL25}, it remains a challenge to efficiently compute the DA-RKHS regularized estimator for large-scale datasets due to the need to solve a large linear system.

\paragraph{Divide-and-conquer method.} To deal with large-scale datasets, the divide-and-conquer (DC) method has been proposed as a simple yet effective approach, alternative to low-rank approximations \cite{scholkopf1998nonlinear,fine2001efficient,chen2024,williams2001using,rudi2015less} and iterative methods \cite{yao2007early,blanchard2016convergence,LL25}. The idea is to partition the dataset into $m$ smaller subsets, compute local estimators on each subset, and then average these local estimators to obtain a global estimator. For kernel ridge regression in forward problems, this method has been shown to achieve optimal convergence rates under certain conditions, provided that the number of partitions does not grow too quickly relative to the sample size \cite{zhang2013divide,zhang2015divide,lin2017distributed}. The DC method has been applied to various problems, including kernel ridge regression (KRR) \cite{xu2018optimal,guo2017learning,mucke2018parallelizing} and functional linear regression \cite{yuan_cai2010,liu2024statistical,liu2025distributed}.

In learning convolution kernels with function-valued outputs, the size of the kernel matrix is determined by the product of the number of output functions and the number of grid points, which grows much more rapidly than in scalar-output settings. Consequently, the DC approach is even more crucial here than in standard KRR or functional linear regression. However, extending existing DC methods to this setting introduces new theoretical and practical challenges, associated with the ill-posedness of the inverse problem and regularization parameter tuning.

%------------------------------------------------------------------
\subsection{Main results: DC-Tikhonov method for learning convolution kernels.}
We analyze DC-Tikhonov estimation with the DA-RKHS in a theoretical setting assuming continuum input data and optimal regularization parameters. Under the assumptions of Theorem~\ref{thm:rate_1phi*}, the DC-Tikhonov method achieves minimax-optimal convergence rates provided that the number of partitions grows sufficiently slowly with the sample size. Specifically, for a true function $\phi_*$ in the Hilbert scale $H^\beta_\rho$ (see Definition \ref{def:SSS}), where $\beta$ characterizes the smoothness of $\phi_*$ and $H^1_\rho$ coincides with the DA-RKHS, we show that the reconstruction error of the DC-Tikhonov estimator $\overline{\phi}_\lambda$ satisfies
\[
\Ebracket{\|\overline{\phi}_\lambda-\phi_*\|_{L^2_\rho}^2}
= O\big(n_0^{-\frac{2\beta r}{2\beta r+2r+1}}\big)
\quad \text{and} \quad
O\big(n_0^{-\frac{\beta}{\beta+1}}\big)
\]
when the normal operator of the inverse problem has polynomially and exponentially decaying spectra $k^{-2r}$ and $\exp(-rk)$, respectively; see Theorem \ref{thm:rate_1phi*}. These rates match the minimax rates established in \cite{ZWL25}, thereby confirming the statistical optimality of the DC-Tikhonov method.

For implementation, we derive divide-and-conquer generalized cross-validation (dGCV) criteria for selecting the regularization parameter. In particular, we introduce a modified, SVD-based dGCV criterion (termed \textsf{dGCV-md}), which requires $O(N n_s)$ storage and 
$O(Nn_s^2)$ leading computational cost, where $N=n_0J$ and $n_s$ is a fixed number of grid points for representing the kernel function. These costs are significantly lower than those of the full-data GCV, which requires $O(N^2)$ storage and $O(N^3)$ computational cost. 

Finally, we evaluate the practical estimator with \textsf{dGCV-md} on Examples \ref{example:IntOpt}--\ref{example:aggregation}. Taking the discretized forward models as exact, we examine reconstruction errors as the sample size increases and compare their empirical decay with reference orders suggested by the theory. We also investigate the effect of partitioning: moderate numbers of groups preserve comparable accuracy over the tested range, whereas excessively small groups can lead to persistent reconstruction error.

The paper is organized as follows. In \cref{sec2}, we review DA-RKHS Tikhonov regularization for learning convolution kernels. 
In \cref{sec3}, we introduce the DC-Tikhonov method and establish its minimax-optimal convergence rates under polynomial and 
exponential spectral decay. \Cref{sec4} presents the computational implementation of the DC-Tikhonov method based on a newly 
derived dGCV criterion. Numerical experiments assessing the practical estimator are reported in \cref{sec5}, and concluding remarks are given in \cref{sec6}.

\paragraph{Notations.} Throughout the paper, we use regular letters like $f, u, G$ or Greek letters like $\phi, \xi, \lambda$ to denote functions or scalars, with their meanings clear from context. Boldface letters such as $\mathbf{G},\mathbf{c},\mathbf{x}$ are used to denote vectors or matrices, and we often write $\mathbf{c}=(c_i)$ or use $\mathbf{c}(i)$ to refer to the $i$-th component of $\mathbf{c}$. We use $0$ and $\mathbf{0}$ to denote a zero function and vector, respectively, and use $\mathbf{I}_k$ to denote the identity matrix of order $k$. For convenience, the specific notations are summarized in \Cref{tab:notations}.
\begin{table}[htb]
  \centering
  \caption{Summary of main notations used throughout the paper.}\label{tab:notations}
  {\renewcommand{\arraystretch}{1.25}\footnotesize
  \begin{tabular}{@{} l l @{\hspace{1.8em}} l l @{}}
    \toprule
    Symbol & Description & Symbol & Description \\
    \midrule
    $\phi, \phi_*$ & Kernel function and true kernel & $R_\phi, g[u]$ & Forward operator and input functional \\
    $\mathcal{D}, \mathcal{D}_i$ & Full dataset and its $i$-th subset & $n_0, J, N$ & Data size, mesh points, $N=n_0J$ \\
    $\rho, \dot\rho$ & Exploration measure and its density & $\Gbar, \LGbar$ & Automatic kernel and normal operator \\
    $\lambda_k, \psi_k$ & Eigenvalues and eigenfunctions of $\LGbar$ & $H_\Gbar, H_\rho^\beta$ & Data-adaptive RKHS and Hilbert scales \\
    $m, n$ & Number of partitions and $n=n_0/m$ & $\lambda$ & Regularization parameter \\
    $\widehat{\phi}_\lambda, \widehat{\phi}_{i,\lambda}, \overline{\phi}_\lambda$ & Full, local, and DC-Tikhonov estimators & $n_s$ & Spatial grid / bin size on $\mathcal{S}$ \\
    $\bg, \widetilde{\bg}, \bf$ & Design matrices and observation vector & $\brho_{_D}, \overline{\bG}_{_D}$ & Empirical density and kernel matrix \\
    \bottomrule
  \end{tabular}}
\end{table}

%%%%%%%%%%%%%%%========
%%%%%%%%%%%%%%%========
%%%%%%%%%%%%%%%========
\section{Automatic reproducing kernel and Tikhonov regularization}\label{sec2}
We briefly review the DA-RKHS for learning convolution kernels via a variational formulation of the inverse problem as introduced in \cite{LL25}. The convolution operator and data jointly induce an automatic reproducing kernel, whose associated RKHS serves as the hypothesis space for estimation. For discrete and finite observations, the corresponding Tikhonov estimator admits a finite-dimensional representation in terms of automatic basis functions. 

The loss function is
\begin{align} 
\mathcal{E}_\mathcal{D}(\phi)= \frac{1}{n_0 J}\sum_{k,j=1}^{n_0,J}| R_\phi[u_k](x_j^k)-f_k(x_j^k) | ^2 , \label{eq:lossFn_empirical0} 
\end{align}
which is the empirical version of the large sample limit loss for the continuum data:
\begin{equation}
    \mathcal{E}(\phi) = \lim_{n_0\to\infty}\mathcal{E}_\mathcal{D}(\phi) = \Ebracket{\int |R_\phi[u](x)-f(x)| ^2\rho_X(dx)}.
\end{equation}
Here, for a fixed deterministic uniform grid $\{x_j\}_{j=1}^J$, $\rho_X$ is the discrete uniform measure $\frac{1}{J}\sum_{j=1}^J \delta_{x_j}$, and for random mesh points, $\rho_X$ is the distribution of the mesh points.

To define an automatic reproducing kernel, we first introduce a weighted function space $L^2_\rho(\calS)$, where the measure $\rho$ defined below quantifies the exploration of the unknown function by the data through the functions $\{g[u_k](x,\cdot)\}_{k}$; hence, it is referred to as an \emph{exploration measure}. 
\begin{definition}[Exploration measure]\label{def:rho}
The exploration measure $\rho$ is a probability measure on $\calS$ with the density function with respect to the Lebesgue measure:
\beq
\label{eq:exp_measure}
\dot\rho(s)=\frac{1}{Z}\Ebracket{\frac{1}{J}\sum_{j=1}^J|  g[u](x_j,s) |^2} = \frac{1}{Z}\Ebracket{\int |  g[u](x,s) |^2\rho_X(dx)}, \, \forall s\in \calS, 
\eeq
where we assume that $0<Z := \sum_{j=1}^{J} \int_\calS  \E [| g[u](x_j,s) |^2]\,  ds /J<+\infty$. 
\end{definition} 

Next, we introduce the automatic reproducing kernel that comes from the quadratic term of the loss function $\calE(\phi)$. For notational simplicity, we write $L^2_{\rho}(\calS)$ and $L^2_{\rho\otimes \rho}(\calS\times\calS)$ as $L^2_\rho$ and $L^2_{\rho\otimes \rho}$, respectively.

\begin{definition}[Automatic reproducing kernel]
\label{def:Gbar}
The automatic reproducing kernel is the function $\Gbar:\calS\times \calS \to \R$ defined by 
  \begin{equation}  \label{eq:G-rho}
  \begin{aligned}
  \Gbar(s,s')= 
  \frac{G(s,s')}{\dot\rho(s)\dot\rho(s')}  \one_{\{\dot\rho(s)\dot\rho(s')>0\}}, \quad   
  G(s,s')=\Ebracket{\int g[u](x,s)g[u](x,s')\rho_X(dx)},
  \end{aligned}
  \end{equation}
where $\dot\rho$ is defined in \eqref{eq:exp_measure}. 
\end{definition}

\begin{lemma}\label{thm:FSOI} 
Suppose the exploration measure $\rho$ defined by \eqref{eq:exp_measure} is well-defined, i.e., the normalization constant $Z$ is finite. The following statements hold true:
 \begin{itemize}
 \item[(a)] $ \Gbar(s,s') $ is in $L^2_{\rho\otimes \rho}$ and symmetric, and the  operator $\LGbar: L^2_\rho \to L^2_\rho$ defined by  
 \beq
 \label{eq:LG}
 \LGbar\phi(s)=\int_{\calS} \phi(s')\Gbar(s,s')\rho(ds') 
 \eeq
  is compact, self-adjoint, and positive. Hence, its eigenvalues $\{\lambda_i\}_{i\geq 1}$ are nonnegative and its orthonormal eigenfunctions $\{ \psi_i\}_{i}$ form a complete basis of $L^2_\rho$.  
\item[(b)] The RKHS of $\Gbar$ is $H_\Gbar=\LGbar^{\frac{1}{2}}(L^2_\rho)$ with inner product 
	 $\innerp{\phi, \phi'}_{H_\Gbar}=\innerp{\LGbar^{-\frac{1}{2}}\phi,\LGbar^{-\frac{1}{2}} \phi' }_{L^2_\rho}. $
    We have $\innerp{\phi,\LGbar\psi}_{H_\Gbar}= \innerp{\phi,\psi}_{L^2_\rho}$ for any $\phi\in H_\Gbar$ and $\psi\in L^2_\rho$.  
	 \end{itemize}
\end{lemma}

We call the space $H_\Gbar$ the \emph{data-adaptive RKHS}, and seek in $H_\Gbar$ a Tikhonov regularized solution by minimizing 
 \begin{equation}\label{regu1}
  \min_{\phi \in H_{\Gbar} } \calE_{\mathcal{D},\lambda}(\phi) := \mathcal{E}_\mathcal{D}(\phi)+\lambda \norm{\phi}_{H_\Gbar}^2, 
 \end{equation}
where $\mathcal{E}_\mathcal{D}$ is given in \eqref{eq:lossFn_empirical0}. As is shown in \cite{LL25}, even though the minimization of the loss function is taken over an infinite-dimensional space $H_\Gbar$, the minimizer actually lies in the finite-dimensional subspace spanned by a finite collection of basis functions.
 
\begin{theorem}[Finite-dimensional representer]\label{thm:Finite-rep}
Given functions $\{g[u_k](x_j^k,\cdot)\}_{k,j=1}^{n_0,J}$, let 
\begin{equation}\label{eq:auto-basis}
\xi_{kj}(s) := \LGbar \bigg[\frac{g[u_k](x_j^k,\cdot)}{\dot\rho(\cdot)}\one_{\{\dot\rho(\cdot)>0\}}\bigg](s) =  \int_\calS \Gbar(s,s') g[u_k](x_j^k,s')	ds'
\end{equation}
for each $k,j$. Then $\xi_{kj}\in H_{\Gbar}$ and  $\innerp{\xi_{kj},\phi}_{H_{\Gbar}}=R_{\phi}[u_k](x_j^k)$.  Let 
\begin{equation}\label{eq:Sigma-f}
\begin{aligned}
\bSigma&=( \innerp{\xi_{kj},\xi_{k'j'}}_{H_{\Gbar}}) \in \R^{n_0J\times n_0J}, \quad \mathbf{f} = (f_k(x_j^k))\in\R^{n_0J} . 
\end{aligned}
\end{equation}
Then the Tikhonov estimator of \eqref{regu1} with $\lambda>0$ is  
\begin{equation}\label{eq:tik-estimator}
	  \widehat \phi_\lambda = \argmin{\phi \in H_{\Gbar} } \calE_{\mathcal{D},\lambda}(\phi) = \sum_{k,j} \widehat c_{kj}\xi_{kj}, \quad \widehat{\mathbf{c}}_\lambda = 	( \bSigma^2 + n_0J \lambda \bSigma)^{\dagger} \bSigma \mathbf{f}, 
\end{equation} 
where $\widehat{\mathbf{c}}_\lambda = (\widehat c_{kj})\in \R^{n_0J} $ is the minimum 2-norm solution of $\min_{\mathbf{c}}\{\frac{1}{n_0J}\|\bSigma\mathbf{c}-\mathbf{f}\|_{2}^{2}+\lambda \mathbf{c}^\top \bSigma  \mathbf{c}\} $. 
\end{theorem}

Tikhonov regularization and iterative methods have been introduced in \cite{LL25}. In these methods, the dense matrix $\bSigma$ requires $O(N^2)$ storage with $N = n_0J$, while finding a solution typically involves a computational cost of order $O(N^3)$ or $O(N^2k)$ with $k$ being the number of iterations. Thus, when $n_0J$ is very large, these storage and computational costs become prohibitively expensive.

%%-----------------------------------------------------------------------
\section{DC-Tikhonov regularization and its convergence rate}\label{sec3}
To overcome the computation and storage bottleneck discussed above, we adapt a divide-and-conquer Tikhonov (DC-Tikhonov) method to the DA-RKHS framework, which was first introduced for kernel ridge regression \cite{zhang2013divide,zhang2015divide,xu2018optimal}. We first evenly partition the full dataset into $m$ disjoint subsets
\begin{equation}\label{partition1}
    \mathcal{D} = \bigcup_{i=1}^{m}\mathcal{D}_{i} \text{ with } \mathcal{D}_{i}=\{(u_k,f_k(x_j^k)), j=1,\dots,J\}_{k=(i-1)n_0/m+1}^{in_0/m},
\end{equation}
so that each subset contains $n_0/m$ input-output pairs. We then compute a regularized estimator on each subset and define the global estimator as the average of these local estimators:
\begin{equation}\label{eq:DC_est} 
    \overline{\phi}_\lambda = \frac{1}{m}\sum_{i=1}^m \widehat{\phi}_{i,\lambda}, \quad 
    \widehat{\phi}_{i,\lambda} = \argmin{\phi \in H_{\Gbar} } \calE_{\mathcal{D}_i,\lambda}(\phi). 
\end{equation}
In this section, we establish convergence rates for the DC-Tikhonov method in the DA-RKHS framework. The practical implementation is presented in \Cref{sec4}.

%------------------------------------------------------------
\subsection{Convergence rate of the DC-Tikhonov estimator}
We establish convergence guarantees for the DC-Tikhonov estimator $\overline{\phi}_\lambda$ and show that it attains the optimal minimax convergence rates derived in \cite{ZWL25}. Our analysis relies on spectral properties of the operator $\LGbar$ defined in \eqref{eq:LG}, which is assumed to be trace class with either polynomially or exponentially decaying positive eigenvalues. We make it clear by the following assumption.

\begin{assumption}\label{assump:trace}
    The operator $\LGbar$ belongs to the trace class and its positive eigenvalues $\{\lambda_k\}_{k=1}^\infty$ decay either polynomially or exponentially, i.e., there exist $b\geq a>0$ such that    
		 \begin{enumerate}[label=$(\mathrm{A\arabic*})$]
		 \item \textbf{Polynomial decay: } $ ak^{-2r}\leq \lambda_k\leq bk^{-2r}$ with $r>1/2$; or  \label{assum:polydecay}
		 \item \textbf{Exponential decay:} $ a\exp(-rk)\leq \lambda_k\leq b\exp(-rk)$ with $r>0$. 
		 \label{assum:expdecay}
		 \end{enumerate}
\end{assumption}

The convergence rate is measured in the mean squared error (MSE), namely $\mathbb{E}[\|\overline{\phi}_\lambda-\phi_*\|_{L_\rho^2}^2]$, where $\phi_*$ denotes the true kernel. In fact, the analysis can be extended to a broader class of Hilbert scales defined below.

\begin{definition}[Hilbert scales]\label{def:SSS} 
Assume that the normal operator $\LGbar$ is of trace class. Denote by $\{\psi_k\}_{k=1}^\infty$ the orthonormal eigenfunctions corresponding to the positive eigenvalues $\{\lambda_k\}_{k=1}^\infty$ in descending order. For $\beta> 0$ and $L>0$, define the Hilbert scale $H^\beta_\rho$ and source set $H_\rho^\beta(L)\subset \ker(\LGbar)^\bot \subset L^2_\rho$ as 
\[
H^\beta_\rho :=\left\{\phi = \sum_{k=1}^\infty \theta_k\psi_k: \|\phi\|_{H^\beta_\rho}^2=\sum_{k=1}^\infty \lambda_k^{-\beta}\theta_k^2 <+\infty \right\}, \  H_\rho^\beta(L) := \{\phi\in H^\beta_\rho: \|\phi\|_{H^\beta_\rho}^2 \leq L^2\}. 
\]
\end{definition}

It is clear that $H^\beta_\rho = \LGbar^{\beta/2}(L_\rho^2)$ and hence $H_\Gbar = H_\rho^1$. In particular, when $\phi_* \in H_\rho^\beta$ with $\beta < 1$, the true kernel does not necessarily belong to $H_\Gbar$. Nevertheless, by Theorem \ref{thm:Finite-rep}, a minimizer of $\calE_{\mathcal{D}_i,\lambda}$ still exists. Furthermore, Theorem \ref{thm:rate_1phi*} will show that the DC-Tikhonov estimator $\overline{\phi}_\lambda$ attains the optimal minimax rates established in \cite{ZWL25}. The following assumption is required in the analysis, which is mainly used in concentration inequalities for controlling extreme cases where $\overline{\phi}_\lambda$ is very far from the true kernel $\phi_*$. The same assumption is also used in \cite{BM18, lin2017distributed} for scalar-valued output problems. Since our output is function-valued, we control the $L^2$-norm rather than the absolute value.

\begin{assumption}\label{assump:L_infty}
    There exists a deterministic constant $\kappa>0$ such that, almost surely,
    \begin{equation}
        \frac{1}{J}\sum_{j=1}^J R_\phi^2[u](x_j) \leq \kappa \|\phi\|^2_{L^2_\rho} \quad \text{for all } \phi\in L^2_\rho.
    \end{equation}
\end{assumption}

We are now ready to state our main results.

\begin{theorem}\label{thm:DC_bound}
    Under {\rm Assumptions \ref{assump:trace}} and {\rm \ref{assump:L_infty}}, if 
    \[\bigg(\frac{(\kappa+\lambda_1)m}{3n_0}+\sqrt{\frac{\kappa\lambda_1 m}{n_0}}\bigg)^2<\lambda\leq 1,\ 0<\beta\leq 4,
    \]
    the DC-Tikhonov estimator \eqref{eq:DC_est} has an error bound
    \begin{align*}
        \Ebracket{\|\overline{\phi}_\lambda-\phi_*\|_{L^2_\rho}^2}&\leq \bigg(\frac{12}{m}+8\bigg)\lambda^{\beta/2}\|\phi_*\|_{H_\rho^\beta}^2 + 12C'\frac{\sigma^2}{n_0}\lambda^{-\alpha}\\
        &\qquad + 16\bigg(1+\frac{1}{m}\bigg)\bigg(\frac{J\sigma^2+\kappa\|\phi_*\|^2_{L_\rho^2}}{\lambda} + \frac{\|\phi_*\|^2_{L_\rho^2}}{\lambda_1}\bigg)\mathrm{Tr}(\LGbar)\exp(-Cn_0\lambda/m),
    \end{align*}
    where $C=\frac{1}{2(\kappa+\lambda_1)/3+2\kappa\lambda_1}$, and the constants $\alpha$ and $C'$ are given by
     $\alpha = \frac{2r+1}{4r},\ C' =\frac{3\sqrt{3}}{16}a^{-\frac{3}{2}}b^{\frac{3}{2}}+\frac{2}{3r}a^{-\frac{6r-1}{4r}}b^{\frac{6r+1}{4r}}$
    if polynomial spectral decay \ref{assum:polydecay} is satisfied, and 
    $
     \alpha=\frac{1}{2}, \ C'=\left(\frac{3\sqrt{3}}{16}+\frac{1}{r}\right)a^{-\frac{3}{2}}b^{\frac{3}{2}}
    $    if exponential spectral decay \ref{assum:expdecay} is satisfied.
\end{theorem}

Theorem \ref{thm:DC_bound} displays the bias-variance decomposition of the mean squared error for the DC-Tikhonov estimator, with an extra concentration term. We can conduct a bias-variance trade-off to find the optimal bounds for such MSE.

\begin{theorem}\label{thm:rate_1phi*}
    Under {\rm Assumptions \ref{assump:trace}} and {\rm \ref{assump:L_infty}}, let $C$ and $C'$ be the constants in {\rm Theorem~\ref{thm:DC_bound}}, for a true kernel $\phi_*$ with $0<\beta\leq 4$ and $\|\phi_*\|_{H_\rho^\beta}\leq L$, if the DC-Tikhonov method takes
    \[
    \lambda = \bigg(\frac{6C'\sigma^2\alpha}{5n_0\beta L^2}\bigg)^{\frac{2}{2\alpha+\beta}}, \quad 
    m \leq \frac{Cn_0\lambda}{2\log n_0} =  \frac{C}{2}\bigg(\frac{6C'\sigma^2\alpha}{5\beta L^2}\bigg)^{\frac{2}{2\alpha+\beta}}\frac{n_0^{\frac{2\alpha+\beta-2}{2\alpha+\beta}}}{\log n_0}
    \]
    with $2\alpha+\beta-2>0$ such that $m\geq 1$ for sufficiently large $n_0$, then
    \begin{itemize}
        \item if polynomial spectral decay \ref{assum:polydecay} is satisfied and $\alpha = (2r+1)/(4r)$, $1-1/(2r) < \beta\leq 4$, we have 
     \[
     \Ebracket{\|\overline{\phi}_\lambda-\phi_*\|_{L^2_\rho}^2}\leq 32L^{\frac{4r+2}{2\beta r+2r+1}}\bigg(\frac{n_0}{C'\sigma^2}\bigg)^{-\frac{2\beta r}{2\beta r+2r+1}} + o\Big(n_0^{-\frac{2\beta r}{2\beta r+2r+1}}\Big);
    \]
    \item if exponential spectral decay \ref{assum:expdecay} is satisfied and $\alpha=1/2, $ $ 1<\beta\leq 4,$ we have 
     \[
     \Ebracket{\|\overline{\phi}_\lambda-\phi_*\|_{L^2_\rho}^2}\leq 32L^{\frac{2}{\beta+1}}\bigg(\frac{n_0}{C'\sigma^2}\bigg)^{-\frac{\beta}{\beta+1}} + o\Big(n_0^{-\frac{\beta}{\beta+1}}\Big).
    \]
    \end{itemize}
\end{theorem}

\begin{remark}[Saturation phenomenon]\label{rmk:saturation}
    The above upper bounds achieve the optimal minimax rates derived in {\rm \cite{ZWL25}}. In particular, we show in {\rm \Cref{app:B}} that {\rm Example \ref{example:IntOpt}} satisfies the assumption of {\rm Theorem \ref{thm:rate_1phi*}}. The restriction $\beta\leq 4$ reflects the well-known saturation phenomenon of Tikhonov regularization {\rm \cite{bauer2007regularization}}: with the $H_\Gbar$-penalty, the squared regularization bias cannot decay faster than $O(\lambda^2)$ even if the true kernel $\phi_*$ possesses higher smoothness with $\beta>4$. On the other hand, when $\beta>4$, since $H_\rho^\beta\subset H_\rho^4$, the DC-Tikhonov estimator still has a sub-optimal convergence rate with $n_0^{-8r/(10r+1)}$ and $n_0^{-4/5}$ for polynomial and exponential spectral decays, respectively.
\end{remark}

\begin{remark}[Upper bound on $m$]\label{rmk:m_bound}
{\rm \Cref{thm:rate_1phi*}} shows that the number of partitions $m$ can grow polynomially with the sample size $n_0$ while preserving the full-sample minimax convergence rate. This upper bound on $m$ is already required in well-posed divide-and-conquer KRR {\rm \cite[Corollaries~4 and~5]{zhang2015divide}}, and is therefore naturally expected in our ill-posed inverse learning extension. Intuitively, each group must contain enough data for its empirical normal operator to approximate $\LGbar$ sufficiently accurately relative to the regularization level $\lambda$. 
\end{remark}

The remainder of this section is devoted to the proofs of Theorem \ref{thm:DC_bound} and \Cref{thm:rate_1phi*}. In the next subsection, we outline the proof strategy and present necessary technical lemmas. The complete proofs are deferred to \Cref{sec3.3}.

%----------------------------------------------------------------------------
\subsection{Proof strategy and main technical lemmas}\label{sec:DC_bias_var_decomp}
This part outlines the strategy for proving \Cref{thm:DC_bound}, which consists of three main steps:
\begin{itemize}[leftmargin=3.5em]
    \item[Step 1.] Establish a bias-variance decomposition among data groups of the divide-and-conquer method. The next steps can then be treated entirely within each data group;
    \item[Step 2.] Project the estimator onto spaces spanned by finitely many eigenfunctions to give bounds for major terms from both bias and variance;
    \item[Step 3.] Establish a concentration inequality to control the probability that the empirical operator (with kernel $\Gbar_\mathcal{D}$) is far from the operator $\LGbar$.
\end{itemize}
The detailed proofs of the technical lemmas are deferred to Appendix~\ref{app:A}.

\paragraph{Step 1.}
We consider the bias-variance decomposition
\begin{align*}
    \Ebracket{\|\overline{\phi}_\lambda-\phi_*\|_{L^2_\rho}^2} 
    &=  \|\E\overline{\phi}_\lambda-\phi_*\|_{L^2_\rho}^2+  \Ebracket{\|\overline{\phi}_\lambda -\E\overline{\phi}_\lambda\|_{L^2_\rho}^2} \\
    &= \|\E\widehat{\phi}_{i,\lambda}-\phi_*\|_{L^2_\rho}^2 + \frac{1}{m}\Ebracket{\|\widehat{\phi}_{i,\lambda}-\E\widehat{\phi}_{i,\lambda}\|_{L^2_\rho}^2} 
\end{align*}
for any fixed $1\leq i\leq m$, since $\{\widehat{\phi}_{i,\lambda}\}_{i=1}^{m}$ are i.i.d. elements in $H_\Gbar$ and $\overline{\phi}_\lambda=\frac{1}{m}\sum_{i=1}^{m}\widehat{\phi}_{i,\lambda}$. Using the bias-variance decomposition for $\widehat{\phi}_{i,\lambda}$, i.e.,
$\Ebracket{\|\widehat{\phi}_{i,\lambda}-\phi_*\|_{L^2_\rho}^2} = \|\E\widehat{\phi}_{i,\lambda}-\phi_*\|_{L^2_\rho}^2+\Ebracket{\|\widehat{\phi}_{i,\lambda}-\E\widehat{\phi}_{i,\lambda}\|_{L^2_\rho}^2},$
we have 
\begin{align}\label{err_decomp}
    \Ebracket{\|\overline{\phi}_\lambda-\phi_*\|_{L^2_\rho}^2}  
    \leq \underbrace{\|\E\widehat{\phi}_{i,\lambda}-\phi_*\|_{L^2_\rho}^2}_{\text{bias}} + \frac{1}{m}\underbrace{\Ebracket{\|\widehat{\phi}_{i,\lambda}-\phi_*\|_{L^2_\rho}^2}}_{\text{variance}} .
\end{align}
Thus, to prove the MSE bound for the DC-Tikhonov estimator, it suffices to control the bias and variance terms of the Tikhonov estimator for each subset. 

To simplify the notations, we use $\widehat{\phi}_\lambda$ for the estimator $\widehat{\phi}_{i,\lambda}$ within each group in the DC-Tikhonov method. The bias term can be upper bounded by Jensen's inequality:
\begin{equation}\label{jensen_bnd}
    \|\E\widehat{\phi}_{\lambda}-\phi_*\|_{L^2_\rho}^2 \leq 
\Ebracket{\bigg\|\Ebracket{\widehat{\phi}_{\lambda}-\phi_*\mid \{u_k,\{x_j^k\}_{j=1}^{J}\}_{k=1}^{n_0}}
\bigg\|_{L^2_\rho}^2},
\end{equation}
where $\Ebracket{\widehat{\phi}_{\lambda}\mid \{u_k,\{x_j^k\}_{j=1}^{J}\}_{k=1}^{n_0}}$ can be treated as the regularized estimator for a noise-free subset, since by {\rm Theorem~\ref{thm:Finite-rep}} $\widehat{\phi}_\lambda$ depends linearly on the noisy observations $\mathbf{f}$ and the zero-mean noise $\epsilon_{k,j}$ is independent of the inputs and mesh points. For simplification, we denote by $\calF_{ux}:=\sigma(\{u_k,\{x_j^k\}_{j=1}^{J}\}_{k=1}^{n_0})$ the $\sigma$-algebra generated by the input functions and points.

\paragraph{Step 2.}
We bound the bias and variance terms via a finite-dimensional reduction approach. Consider the subset $\mathcal{D}_i$ containing $n:=n_0/m$ functions that leads to the Tikhonov estimator $\widehat{\phi}_{\lambda}$, which is the minimizer of
\[
\frac{1}{nJ}\sum_{l=1}^n\sum_{j=1}^J\left[R_\phi[u_l](x_j^l)-f_l(x_j^l)\right]^2 + \lambda\|\phi\|_{H_{\Gbar}}^2,
\]
and hence is the zero point of the Fréchet derivative over $H_\Gbar$:
\begin{equation}\label{eq:Grad_loss}
\frac{1}{nJ}\sum_{l=1}^n\sum_{j=1}^J \xi_{lj}(R_{\widehat{\phi}_\lambda-\phi_*}[u_l](x_j^l) - \epsilon_{l,j}) + \lambda \widehat{\phi}_\lambda = 0.
\end{equation}
Now consider the above equation in the subspace spanned by the first $d$ eigenfunctions of $\LGbar$. Let 
\begin{equation}
    \phi_* = \sum_{k=1}^\infty \theta_k^* \psi_k, \quad 
    \widehat{\phi}_\lambda-\phi_* = \sum_{k=1}^\infty \delta_k \psi_k, \quad 
    v_{lj} = v_{lj}^d := \sum_{k=d+1}^\infty \delta_k\innerp{\xi_{lj}, \psi_k}_{H_{\Gbar}} .
\end{equation}
Taking the inner product of \eqref{eq:Grad_loss} with $\psi_k$ in $H_\Gbar$, recalling that $\innerp{\xi_{lj},\phi}_{H_{\Gbar}} = R_{\phi}[u_l](x_j^l)$ by \Cref{thm:Finite-rep}, we have
\begin{align*}
    0 & = \frac{1}{nJ}\sum_{l=1}^n\sum_{j=1}^J R_{\psi_k}[u_l](x_j^l)\bigg( \sum_{k'=1}^\infty \delta_{k'}\innerp{\xi_{lj}, \psi_{k'}}_{H_{\Gbar}}  - \epsilon_{l,j}\bigg) + \lambda \innerp{\widehat{\phi}_\lambda,\psi_k}_{H_{\Gbar}} \\
    & = \frac{1}{nJ}\sum_{l=1}^n\sum_{j=1}^J R_{\psi_k}[u_l](x_j^l)\bigg(\sum_{k'=1}^d \delta_{k'}R_{\psi_{k'}}[u_l](x_j^l) + v_{lj} - \epsilon_{l,j}\bigg) + \frac{\lambda}{\lambda_k} (\delta_k+\theta_k^*), \quad 1\leq k\leq d. 
\end{align*}
By letting $\bv=\bv^d:=(v_{11},\cdots,v_{1J},v_{21},\cdots,v_{nJ})^\top\in \R^{nJ}$, $\boldsymbol{\epsilon} :=(\epsilon_{1,1},\cdots,\epsilon_{1,J},\cdots,\epsilon_{n,J})^\top\in \R^{nJ}$, $\boldsymbol{\delta}^d = (\delta_1,\cdots,\delta_d)^\top$, $\boldsymbol{\theta}^d_*=(\theta_1^*,\cdots,\theta_d^*)^\top$, $\boldsymbol{\Lambda}=\boldsymbol{\Lambda}_d:=\mathrm{diag}(\lambda_1,\cdots,\lambda_d)$, and
\begin{equation*}
    \boldsymbol{\Phi}=\boldsymbol{\Phi}_d := \begin{bmatrix}
        R_{\psi_1}[u_1](x_1^1) & \ldots & R_{\psi_d}[u_1](x_1^1)\\
        \vdots               &        & \vdots \\
        R_{\psi_1}[u_1](x_J^1) & \ldots & R_{\psi_d}[u_1](x_J^1)\\
        \vdots               &        & \vdots \\
        R_{\psi_1}[u_n](x_J^n) & \ldots & R_{\psi_d}[u_n](x_J^n)
    \end{bmatrix}\in\R^{nJ\times d},
\end{equation*}
we can rewrite \eqref{eq:Grad_loss} in the matrix form:
\begin{equation}\label{eq:sol_matrix}
    \bigg(\frac{1}{nJ}\boldsymbol{\Phi}^\top\boldsymbol{\Phi}+\lambda\boldsymbol{\Lambda}^{-1}\bigg)\boldsymbol{\delta}^d = \frac{1}{nJ}\boldsymbol{\Phi}^\top\boldsymbol{\epsilon} - \frac{1}{nJ}\boldsymbol{\Phi}^\top \bv-\lambda\boldsymbol{\Lambda}^{-1}\boldsymbol{\theta}^d_*.
\end{equation}
Since the value of $\bPhi$ is determined by $\{u_l\}_{l=1}^{n}$ and $\{x^l_j\}_{l,j=1}^{n,J}$ whereas $\{\epsilon_{l,j}\}_{l,j=1}^{n,J}$ are independent of $\calF_{ux}$, taking conditional expectation on both sides of \eqref{eq:sol_matrix}, we obtain 
\begin{equation}\label{eq:sol_matrix_cond}
    \bigg(\frac{1}{nJ}\bPhi^\top\bPhi+\lambda\bLambda^{-1}\bigg)\Ebracket{\bdelta^d\mid \calF_{ux}} = - \frac{1}{nJ}\bPhi^\top \Ebracket{\bv\mid \calF_{ux}} -\lambda\bLambda^{-1}\btheta^d_*.
\end{equation}
The above two equations can be used to establish upper bounds for the variance term $\E[\|\widehat{\phi}_\lambda-\phi_*\|_{L^2_\rho}^2]$ and bias term $\E[\|\E[\widehat{\phi}_\lambda-\phi_*\mid \calF_{ux}]\|_{L^2_\rho}^2]$, as $d$ grows to infinity. The following two lemmas are required.

\begin{lemma}\label{lem:bias}
    It holds that
    $\limsup_{d\to\infty}\|\lambda(\bLambda_d+\lambda\bLambda_d^{-1})^{-1}\bLambda_d^{-1}\btheta^d_*\|^2\leq \lambda^{\beta/2} \norm{\phi_*}_{H_\rho^\beta}^2$ for $0<\beta\leq 4$.
\end{lemma}

\begin{lemma}\label{lem:var_err}
    Under {\rm Assumption \ref{assump:trace}}, the following statements hold.
    \begin{itemize}
        \item If the polynomial decay condition {\rm \ref{assum:polydecay}} is satisfied and $\lambda\leq 1$, then
    \[
    \Ebracket{\limsup_{d\to\infty}\Big\|(\bLambda_d+\lambda\bLambda_d^{-1})^{-1}\frac{1}{nJ}\bPhi_d^\top\bepsilon\Big\|^2}\leq C'\frac{\sigma^2}{n}\lambda^{-\frac{2r+1}{4r}},
    \]
    where $   C'=\frac{3\sqrt{3}}{16}a^{-\frac{3}{2}}b^{\frac{3}{2}}+\frac{2}{3r}a^{-\frac{6r-1}{4r}}b^{\frac{6r+1}{4r}}$;
    \item If the exponential decay condition {\rm \ref{assum:expdecay}} is satisfied, then
    \[
    \Ebracket{\limsup_{d\to\infty}\Big\|(\bLambda_d+\lambda\bLambda_d^{-1})^{-1}\frac{1}{nJ}\bPhi_d^\top\bepsilon\Big\|^2}\leq C'\frac{\sigma^2}{n}\lambda^{-\frac{1}{2}},
    \]
    where $C' = \left(\frac{3\sqrt{3}}{16}+\frac{1}{r}\right)a^{-\frac{3}{2}}b^{\frac{3}{2}}$.
    \end{itemize}
\end{lemma}

There is a non-local term in both \eqref{eq:sol_matrix} and \eqref{eq:sol_matrix_cond}. The next lemma shows that it disappears as $d$ goes to infinity.
\begin{lemma}\label{lem:nonlocal}
    Under {\rm Assumption \ref{assump:L_infty}}, it holds almost surely that
    \begin{align*}
        \bigg\|(\bLambda+\lambda\bLambda^{-1})^{-1}\frac{1}{nJ}\bPhi^\top \bv\bigg\|^2
        &\to 0\text{ as }d\to\infty; \\
        \bigg\|(\bLambda+\lambda\bLambda^{-1})^{-1}\frac{1}{nJ}\bPhi^\top \Ebracket{\bv\mid \calF_{ux}}\bigg\|^2
        &\to 0\text{ as }d\to\infty.
    \end{align*}
\end{lemma}

\paragraph{Step 3.}
We establish a concentration inequality to deal with the random normal matrix $\frac{1}{nJ}\bPhi^\top\bPhi$ and its mean matrix $\bLambda = \E[\frac{1}{nJ}\bPhi^\top\bPhi]$, whose $(k,k')$-th entry is 
\begin{align*}
    \frac{1}{nJ}\sum_{l=1}^n\sum_{j=1}^J \E[R_{\psi_k}[u_l](x_j^l)R_{\psi_{k'}}[u_l](x_j^l)] &= \E[\int R_{\psi_k}[u](x)R_{\psi_{k'}}[u](x)\rho_X(dx)]\\
    &= \innerp{\psi_k,\LGbar\psi_{k'}}_{L^2_\rho} = \lambda_k \delta_{k,k'}.
\end{align*}
The matrix to be inverted is
\begin{align*}
    \frac{1}{nJ}\bPhi^\top\bPhi+\lambda\bLambda^{-1} &= \bLambda+\lambda\bLambda^{-1} + \bigg(\frac{1}{nJ}\bPhi^\top\bPhi-\bLambda\bigg)\\
    &= \big(\bLambda+\lambda\bLambda^{-1}\big)\bigg(\mathbf{I}+\big(\bLambda+\lambda\bLambda^{-1}\big)^{-1}\bigg(\frac{1}{nJ}\bPhi^\top\bPhi-\bLambda\bigg)\bigg).
\end{align*}
We deal with this random matrix in the following three steps:
\begin{itemize}
    \item Show that with high probability $\bigg\|\big(\bLambda+\lambda\bLambda^{-1}\big)^{-1}\bigg(\frac{1}{nJ}\bPhi^\top\bPhi-\bLambda\bigg)\bigg\|\leq \frac{1}{2}$;
    \item When the above happens, 
    \begin{equation}\label{ineq:2}
        \bigg\|\bigg(\mathbf{I}+\big(\bLambda+\lambda\bLambda^{-1}\big)^{-1}\bigg(\frac{1}{nJ}\bPhi^\top\bPhi-\bLambda\bigg)\bigg)^{-1}\bigg\|\leq 2;
    \end{equation}
    \item When $\bigg\|\big(\bLambda+\lambda\bLambda^{-1}\big)^{-1}\bigg(\frac{1}{nJ}\bPhi^\top\bPhi-\bLambda\bigg)\bigg\|> \frac{1}{2}$, use the following control:
\end{itemize}

\begin{lemma}\label{lem:naive}Under {\rm Assumption \ref{assump:L_infty}}, it holds that
    \[\E[\|\widehat{\phi}_\lambda-\phi_*\|_{L_\rho^2}^2\mid \calF_{ux}]
    \leq 2\lambda_1(J\sigma^2 + \kappa\|\phi_*\|_{L^2_\rho}^2)/\lambda + 2\|\phi_*\|_{L_\rho^2}^2.\]
\end{lemma}

For the first step, we have the following concentration inequality.

\begin{lemma}\label{lem:concen}
    Under {\rm Assumption \ref{assump:L_infty}}, define the event 
    \begin{equation}\label{event1}
        E_d:=\bigg\{\bigg\|\big(\bLambda+\lambda\bLambda^{-1}\big)^{-1}\bigg(\frac{1}{nJ}\bPhi^\top\bPhi-\bLambda\bigg)\bigg\|> \frac{1}{2}\bigg\} .
    \end{equation}
    It holds for $\big(\frac{(\kappa+\lambda_1)m}{3n_0}+\sqrt{\frac{\kappa\lambda_1 m}{n_0}}\big)^2<\lambda\leq 1$ that 
    \begin{align}
        \P(E_d) \leq \P\bigg(\bigg\|\frac{1}{nJ}\bPhi_d^\top\bPhi_d-\bLambda_d\bigg\|\geq\sqrt{\lambda}\bigg)
        \leq  8\frac{\mathrm{Tr}(\LGbar)}{\lambda_1}\exp\big(-Cn\lambda\big),
    \end{align}
    where $C=1/(2(\kappa+\lambda_1)/3+2\kappa\lambda_1)$. 
\end{lemma}

Now we have all the ingredients for proving the main results.

%----------------------------------------------------------
\subsection{Proofs of the main results}\label{sec3.3}
We give the proofs of Theorem \ref{thm:DC_bound} and \Cref{thm:rate_1phi*}.

\begin{proof}[Proof of Theorem \ref{thm:DC_bound}]
    Using the bias-variance decomposition \eqref{err_decomp} and \eqref{jensen_bnd}, we have
    \begin{align}\label{err_bnd1}
        \Ebracket{\|\overline{\phi}_\lambda-\phi_*\|_{L^2_\rho}^2}
        \leq \Ebracket{\bigg\|\Ebracket{\widehat{\phi}_{\lambda}-\phi_*\mid \calF_{ux}}\bigg\|_{L^2_\rho}^2} + \frac{1}{m}\Ebracket{\|\widehat{\phi}_{\lambda}-\phi_*\|_{L^2_\rho}^2}.
    \end{align}
    Recall the finite-dimensional projection onto $\mathspan{\psi_1,\cdots,\psi_d}$, that is, $\widehat{\phi}_\lambda-\phi_* = \sum_{k=1}^\infty \delta_k \psi_k$ and $\bdelta^d = (\delta_1,\cdots,\delta_d)^\top$. By Parseval's identity, it holds almost surely that $\|\widehat{\phi}_{\lambda}-\phi_*\|_{L^2_\rho}^2 = \lim_{d\to\infty}\|\bdelta^d\|^2$ and $\|\E[\widehat{\phi}_{\lambda}-\phi_*\mid \calF_{ux}]\|_{L^2_\rho}^2=\lim_{d\to\infty}\|\E[\bdelta^d\mid  \calF_{ux}]\|^2.$
    Here, $\bdelta^d$ and $\Ebracket{\bdelta^d\mid  \calF_{ux}}$ satisfy \eqref{eq:sol_matrix} and \eqref{eq:sol_matrix_cond}, respectively. Note that $\bPhi_d^\top\bPhi_d/(nJ)-\bLambda_d$ is a submatrix of $\bPhi_{d+1}^\top\bPhi_{d+1}/(nJ)-\bLambda_{d+1}$, so the operator norm is non-decreasing as $d\to\infty$. 
    Using Lemma \ref{lem:concen}, we have
    \begin{align*}
        \P\left(\bigcup_{d=1}^\infty E_d \right) &\leq 
        \P\bigg(\bigcup_{d=1}^\infty\bigg\{\bigg\|\frac{1}{nJ}\bPhi_d^\top\bPhi_d-\bLambda_d\bigg\|\geq\sqrt{\lambda}\bigg\} \bigg)\\
        &= \lim_{d\to\infty} \P\bigg(\bigg\|\frac{1}{nJ}\bPhi_d^\top\bPhi_d-\bLambda_d\bigg\|\geq\sqrt{\lambda} \bigg)\leq  8\frac{\mathrm{Tr}(\LGbar)}{\lambda_1}\exp\big(-Cn\lambda\big).
    \end{align*}
    Let $E:=\bigcup_{d=1}^\infty E_d$. We bound the error on $E$ and $E^c$ separately. On $E$, applying {\rm Lemma~\ref{lem:naive}}, we have
    \begin{align*}
        &\Ebracket{\|\widehat{\phi}_\lambda-\phi_*\|^2_{L^2_\rho}\mathbf{1}_E}
        = \Ebracket{\Ebracket{\|\widehat{\phi}_\lambda-\phi_*\|_{L^2_\rho}^2\mathbf{1}_E\mid \calF_{ux}}}= \Ebracket{\Ebracket{\|\widehat{\phi}_\lambda-\phi_*\|_{L^2_\rho}^2\mid \calF_{ux}}\mathbf{1}_E}\\
        \leq\, & \Ebracket{\bigg(\frac{2\lambda_1}{\lambda}(J\sigma^2+\kappa\|\phi_*\|^2_{L_\rho^2}) + 2\|\phi_*\|^2_{L_\rho^2}\bigg)\mathbf{1}_E}\leq \bigg(\frac{2\lambda_1}{\lambda}(J\sigma^2+\kappa\|\phi_*\|^2_{L_\rho^2}) + 2\|\phi_*\|^2_{L_\rho^2}\bigg)\P(E)\\
        \leq\, & 16\bigg(\frac{J\sigma^2+\kappa\|\phi_*\|^2_{L_\rho^2}}{\lambda} + \frac{\|\phi_*\|^2_{L_\rho^2}}{\lambda_1}\bigg)\mathrm{Tr}(\LGbar)\exp(-Cn\lambda).
    \end{align*}
    On $E^c$, we have \eqref{ineq:2} and thus
    \begin{align*}
        \|\bdelta^d\|^2\mathbf{1}_{E^c}&\leq 4\bigg\|\big(\bLambda+\lambda\bLambda^{-1}\big)^{-1}\bigg(\frac{1}{nJ}\bPhi^\top\bepsilon - \frac{1}{nJ}\bPhi^\top \bv-\lambda\bLambda^{-1}\btheta^d_*\bigg)\bigg\|^2\\
        &\leq 12\bigg(\bigg\|\big(\bLambda+\lambda\bLambda^{-1}\big)^{-1}\frac{1}{nJ}\bPhi^\top\bepsilon\bigg\|^2 + \bigg\|\big(\bLambda+\lambda\bLambda^{-1}\big)^{-1}\frac{1}{nJ}\bPhi^\top \bv\bigg\|^2\\
        &\qquad\quad + \bigg\|\big(\bLambda+\lambda\bLambda^{-1}\big)^{-1}\lambda\bLambda^{-1}\btheta^d_*\bigg\|^2\bigg).
    \end{align*}
    Letting $d\to \infty$ and recalling Lemma \ref{lem:nonlocal}, we have
    \begin{align*}
        &\|\widehat{\phi}_\lambda-\phi_*\|^2_{L^2_\rho}\mathbf{1}_{E^c} = \lim_{d\to\infty}\|\bdelta^d\|^2\mathbf{1}_{E^c}\\
        \leq \, & 12 \limsup_{d\to\infty}\bigg(\bigg\|\big(\bLambda_d+\lambda\bLambda_d^{-1}\big)^{-1}\frac{1}{nJ}\bPhi_d^\top\bepsilon\bigg\|^2 + \bigg\|\big(\bLambda_d+\lambda\bLambda_d^{-1}\big)^{-1}\lambda\bLambda_d^{-1}\btheta^d_*\bigg\|^2\bigg),
    \end{align*}
    Combining Lemma \ref{lem:bias} and Lemma \ref{lem:var_err}, we have
    \begin{align*}
        \E[\|\widehat{\phi}_\lambda-\phi_*\|^2_{L^2_\rho}\mathbf{1}_{E^c}]\leq \,&12\lambda^{\beta/2}\|\phi_*\|_{H_\rho^\beta}^2 + 12C'\frac{\sigma^2}{n}\lambda^{-\alpha},
    \end{align*}
    where $\alpha=(2r+1)/(4r)$ for polynomial decay \ref{assum:polydecay}, and $\alpha=1/2$ for exponential decay \ref{assum:expdecay}. Combining the above estimations, we obtain
    \begin{equation*}
        \Ebracket{\|\widehat{\phi}_\lambda-\phi_*\|_{L^2_\rho}^2}\leq 12\lambda^{\beta/2}\|\phi_*\|_{H_\rho^\beta}^2 + 12C'\frac{\sigma^2}{n}\lambda^{-\alpha}+ 16\bigg(\frac{J\sigma^2+\kappa\|\phi_*\|^2_{L_\rho^2}}{\lambda} + \frac{\|\phi_*\|^2_{L_\rho^2}}{\lambda_1}\bigg)\mathrm{Tr}(\LGbar)\exp(-Cn\lambda).
    \end{equation*}
    For $\E[\|\E[\widehat{\phi}_\lambda-\phi_*\mid \calF_{ux}]\|_{L^2_\rho}^2]$, the derivation is analogous: on $E$, conditional Jensen's inequality yields $\|\E[\widehat{\phi}_\lambda-\phi_*\mid \calF_{ux}]\|_{L^2_\rho}^2 \mathbf{1}_E \leq \E[\|\widehat{\phi}_\lambda-\phi_*\|_{L^2_\rho}^2\mid \calF_{ux}]\mathbf{1}_E$ a.s., which is controlled by Lemma~\ref{lem:naive} as above; on $E^c$, applying \eqref{eq:sol_matrix_cond}, \eqref{ineq:2}, Lemma~\ref{lem:nonlocal}, and Lemma~\ref{lem:bias} gives the same bound with the factor $12$ replaced by $8$ due to the absence of the noise term, yielding
    \[
    \Ebracket{\bigg\|\Ebracket{\widehat{\phi}_{\lambda}-\phi_*\mid \calF_{ux}}\bigg\|_{L^2_\rho}^2} \leq 8\lambda^{\beta/2}\|\phi_*\|_{H_\rho^\beta}^2 + 16\bigg(\frac{J\sigma^2+\kappa\|\phi_*\|^2_{L_\rho^2}}{\lambda} + \frac{\|\phi_*\|^2_{L_\rho^2}}{\lambda_1}\bigg)\mathrm{Tr}(\LGbar)\exp(-Cn\lambda).
    \]
    Substituting this bound and the variance bound above into \eqref{err_bnd1} with $n=n_0/m$ gives the desired error bound.
\end{proof}

\medskip

\begin{proof}[Proof of Theorem \ref{thm:rate_1phi*}]
    The optimal value of $\lambda$ depends on the trade-off between the total bias term $(12/m+8)\lambda^{\beta/2}\|\phi_*\|_{H_\rho^\beta}^2\leq 20 \lambda^{\beta/2}L^2$ and the variance $12C'\sigma^2\lambda^{-\alpha}/n_0$ in \Cref{thm:DC_bound}. Define the trade-off function
    $
    h_1(\lambda):=20 \lambda^{\beta/2}L^2 + 12C'\frac{\sigma^2}{n_0}\lambda^{-\alpha}.
    $
    A straightforward calculation shows that the minimizer of $h_1(\lambda)$ is given by
    $
    \lambda = \bigg(\frac{6}{5}\frac{C'\sigma^2\alpha}{n_0\beta L^2}\bigg)^{\frac{2}{2\alpha+\beta}}.
    $
    Substituting this choice of $\lambda$ into $h_1(\lambda)$ yields
    \[
    h_1(\lambda) = \bigg(20\bigg(\frac{6\alpha}{5\beta}\bigg)^{\frac{\beta}{2\alpha+\beta}}+12\bigg(\frac{6\alpha}{5\beta}\bigg)^{-\frac{2\alpha}{2\alpha+\beta}}\bigg)L^{\frac{4\alpha}{2\alpha+\beta}}\bigg(\frac{C'\sigma^2}{n_0}\bigg)^{\frac{\beta}{2\alpha+\beta}}\leq 32 L^{\frac{4\alpha}{2\alpha+\beta}}\bigg(\frac{C'\sigma^2}{n_0}\bigg)^{\frac{\beta}{2\alpha+\beta}}.
    \]
    Finally, we bound the last term in the inequality of Theorem \ref{thm:DC_bound}. When $m\leq Cn_0\lambda/(2\log n_0)$, we have $\exp(-Cn_0\lambda/m) \leq n_0^{-2}$ and $\exp(-Cn_0\lambda/m)/\lambda= O(n_0^{2/(2\alpha+\beta)-2}) = o(n_0^{-\beta/(2\alpha+\beta)}),$ since $\alpha = 1/2$ or $(2r+1)/(4r)>1/2$ and $(2+\beta)/(2\alpha+\beta) \leq (2+\beta)/(1+\beta) < 2.$ Substituting the corresponding values of $\alpha$ for the exponential and polynomial decay cases yields the desired upper bounds.
\end{proof}

%%-----------------------------------------------------------------------
\section{Implementation of the DC-Tikhonov method}\label{sec4}
The main challenge in the implementation of the DC-Tikhonov method is to select the regularization parameter $\lambda$. We propose a divide-and-conquer generalized cross validation (dGCV) method to select $\lambda$ by adopting the approach in \cite{xu2018optimal} for kernel ridge regression.

%--------------------------------------------------------------
\subsection{Approximation from discrete data}\label{sec:disc-uniform}
To connect with the theoretical framework, we first introduce the finite sample approximation of the exploration measure $\rho$ and the reproducing kernel $\Gbar$. Here, we assume that we have a finite sample of semi-continuum data $\{g_{kj}(\cdot):= g[u_k](x_j^k,\cdot)\}_{k,j=1}^{n_0,J}$; these functions are unavailable from the discrete data $\{u_k(x_j^k)\}_{k,j=1}^{n_0,J}$ and will be approximated below. 

The empirical exploration measure is computed as follows:
 \begin{equation*}
 \dot\rho_\mathcal{D}(s)=\frac{1}{n_0 J Z_\mathcal{D}} \sum_{k,j=1}^{n_0,J} | g_{kj}(s)|^2 , \, \forall s\in \calS, 
 \end{equation*}
 where $Z_\mathcal{D} = \frac{1}{n_0 J} \sum_{k,j=1}^{n_0,J} \int_\calS  |  g_{kj}(s) |^2\,  ds$ is the normalization constant. The empirical version of the automatic reproducing kernel in \eqref{eq:G-rho} is defined by:
\begin{equation*}  
  \begin{aligned}
  \Gbar_\mathcal{D}(s,s')= 
  \frac{G_\mathcal{D}(s,s')}{\dot\rho_\mathcal{D}(s)\dot\rho_\mathcal{D}(s')}  \one_{\{\dot\rho_\mathcal{D}(s)\dot\rho_\mathcal{D}(s')>0\}}, \quad   G_\mathcal{D}(s,s')= 	\frac{1}{n_0 J}\sum_{k,j=1}^{n_0,J} g_{kj}(s)g_{kj}(s') . 
  \end{aligned}
  \end{equation*}
  Correspondingly, the feature map and the Gram matrix are defined as follows: 
 $$
 \xi_{kj}^{\mathcal{D}}(s)  = \int \Gbar_{\mathcal{D}}(s,s')g_{kj}(s')ds', \quad
\bSigma_{\mathcal{D}} =(\innerp{ \xi_{kj}^{\mathcal{D}}, \xi_{k'j'}^{\mathcal{D}}}_{H_{\Gbar_{\mathcal{D}}}} ). 
$$

To assemble the regression matrices and vectors from the discrete data, we consider two cases of data mesh: uniform grid and random spatial locations. The uniform grid case is for a one-dimensional domain, which allows for a straightforward approximation of the integrals in the exploration measure and the Gram matrix. The random spatial locations case works for multi-dimensional domains and requires additional considerations for numerical integration and interpolation. 

\paragraph{Uniform grid case.} Consider the first case, in which $\{x_j^k\}_{j=1}^J$ in \eqref{eq:data} is a uniform grid of $[0,1]$ fixed for all $k$, i.e., $x_j^k= x_j$ for all $k$; and all the functions $u_k$ are observed at a fixed uniform grid $\{y_j\}$ that includes $\{x_j\}$. To numerically approximate the integrals in the exploration measure and form the matrix $\bSigma_{\mathcal{D}}$, the starting point is to approximate the functions $\{ g_{kj}(\cdot)\}_{k,j=1}^{n_0,J}$. Note that the explicit forms of these functions are unavailable since the data only provide $\{u_k(y_i)\}$, values of these functions at finitely many points. For the operators in Examples \ref{example:IntOpt}--\ref{example:aggregation}, the data only define $g_{kj}(s_l)$ with $s_l = l/J$ for $1\leq l\leq J$, and one may use a rougher mesh for $s$ than these $J$ points. For generality, let the mesh points for $s$ be $\{s_l\}_{l=1}^{n_s}$. We denote values of the functions $\{g_{kj}(\cdot)\}_{k,j=1}^{n_0,J}$ at these mesh points by a vector 
\[
 \quad \bg_{kj} = (g[u_k](x_j,s_l))_{l\leq n_s} \in \R^{1\times n_s}, \quad 1\leq k\leq n_0, 1\leq j\leq J. 
\]  
The functions $\{g[u_k](x_j,\cdot)\}$ can then be approximated by various approaches, such as splines, wavelets, or Fourier series. For simplicity, we consider piecewise constant approximations, i.e., 
\begin{equation*}
\widehat g_{kj}(s)= \sum_{l=1}^{n_s}  g[u_k](x_j,s_l) \mathbf{1}_{I_l}(s),	
\end{equation*}
with $I_l= (s_{l-1},s_l]$ and $s_0=0$. Correspondingly, we have piecewise constant approximations $\widehat\rho_{_D}$, $\widehat G_{_D}(\cdot,\cdot)$, $\widehat \Gbar_{_D}(\cdot,\cdot)$, and $\widehat \xi_{kj}^{D}$; we denote the evaluations of them  
using the discrete data by $\brho_{_D}$, $\mathbf{G}_{_D}$, $\overline{\bG}_{_D}$, and $\bxi_{kj}$, and we denote the counterpart of $\bSigma_{\mathcal{D}}$ by $\bSigma_{_D}$. We summarize these quantities in \Cref{tab:Data-approx}.

\begin{table}[htb]
  \caption{Functions and arrays from the semi-continuum and discrete data. 
  }  \label{tab:Data-approx}
  {\renewcommand{\arraystretch}{1.5}%
  {\centering \footnotesize
  \begin{tabular}{ l |  l  | l }
  \toprule
  \hline 
  Semi-continuum Data  &  Discrete Data  & Vector/Arrays  \\
  \hline  
  $g_{kj}(s):= g[u_k](x_j^k,s)$  &   $\widehat{g}_{kj}(s)= \sum_{l=1}^{n_s}  g_{kjl} \mathbf{1}_{I_l}(s)$,  & $\bg_{kj} = (g_{kjl})_{1\leq l\leq n_s} \in \R^{1\times n_s}$  
\\
             &   with $g_{kjl}:= g[u_k](x_j^k,s_l)$    & $\bg = (\bg_{kj})  \in \R^{n_0J\times n_s} $ 
\\
   $f_k(x)$              &    & $\mathbf{f} = (f_k(x_j))\in \R^{n_0J \times 1}$
\\ \hline 
 $\dot\rho_{\mathcal{D}}(s) \propto \sum_{kj}  |g_{kj}(s)|^2$ & $\widehat{\dot \rho}_{_D}(s)\propto   \sum_{kjl} |g_{kjl}|^2 \mathbf{1}_{I_l}(s)$   & $\brho_{_D} \propto \sum_{kj}\bg_{kj}\odot\bg_{kj} \in \R^{1\times n_s}$  
 \\
 $G_{\mathcal{D}}(s,s') = \frac{1}{n_0J}\sum_{kj}g_{kj}(s)g_{kj}(s')$  & $\widehat G_{_D}(s,s') $ & $\bG_{_D} = \frac{1}{n_0J} \bg^\top \bg  \in \R^{n_s\times n_s} $  
 \\ 
 $\Gbar_{\mathcal{D}}(s,s')=  \frac{G_{\mathcal{D}}(s,s')}{\dot \rho_{\mathcal{D}}(s) \dot \rho_{\mathcal{D}}(s')}\one_{\{\dot\rho_{\mathcal{D}}(s)\dot\rho_{\mathcal{D}}(s')>0\}}$ & $
\widehat{\Gbar}_{_D}(s,s')$  & $\overline{\bG}_{_D} = \mathrm{diag}(\brho_{_D})^{\dagger}\bG_{_D}\mathrm{diag}(\brho_{_D})^{\dagger} \in \R^{n_s\times n_s} $  
\\ 
  \hline 
         $\xi_{kj}^{\mathcal{D}}(s)  = \int \Gbar_{\mathcal{D}}(s,s')g_{kj}(s')ds'$  & $\widehat \xi_{kj}^{_D}(s)$  & $\bxi_{kj} = \bg_{kj} \overline{\bG}_{_D} |\Delta s| \in \R^{1\times n_s} $   \\
           &      $ \hspace{9mm} = \sum_{l=1}^{n_s}\bxi_{kj}(l) \mathbf{1}_{I_l}(s)$               & $\bxi= \bg \overline{\bG}_{_D} |\Delta s|\in \R^{n_0J\times n_s} $ \\
         $\bSigma_{\mathcal{D}} =(\innerp{ \xi_{kj}^{\mathcal{D}}, \xi_{k'j'}^{\mathcal{D}}}_{H_{\Gbar_{\mathcal{D}}}} ) $ &  & $\bSigma_{_D}=\bg  \bxi^\top |\Delta s|  \in \R^{n_0J\times n_0J} $ \\
  \hline
 $ \mathcal{E}_\mathcal{D}(\phi)$ &   \multicolumn{2}{|c}{$\widehat{\mathcal{E}_\mathcal{D}}(\phi) = \widehat{\mathcal{E}_\mathcal{D}}(\bc) = \frac{1}{n_0J}\|\bSigma_{_D}\bc -\bf \|_2^2 $ }\\  
\hline \bottomrule 
  \end{tabular} \\
 $^*$ The large $n_0J\times n_0J$ matrix $\bSigma_{_D}$ is not computed in the divide-and-conquer implementation. It is used in the full GCV method. 
  }
  }
\end{table}

\paragraph{Random-location case.} For each $k$, let the input locations $\{y_i^k\}_{i=1}^{J_u}$ and output locations $\{x_j^k\}_{j=1}^{J}$ be sampled independently and uniformly from $\calX_u$ and $\calX_{\mathrm{obs}}$, respectively. We require that $\calX_{\mathrm{obs}}-\calS \subset \calX_u$, i.e.,  $x_j^k-s\in \calX_u$ for all $x_j^k\in\calX_{\mathrm{obs}}$ and $s\in\calS$. For example, in the numerical tests, we take $\calX_u=[-2,2]^d$, $\calS=[0,1]^d$, and $\calX_{\mathrm{obs}}=[-1,2]^d$. 

For simplicity, we focus on the integral operator in Example \ref{example:IntOpt}.
Given data $\{y_i^k,u_k(y_i^k), x_j^k$, $f_k(x_j^k)\}_{i=1,j=1,k=1}^{J_u,J,n_0}$, we approximate the integral in the operator $R_\phi[u]$ by a Monte Carlo sum over the sampled input locations $\{y_i^k\}$; that is, for each pair $(k,j)$, let 
\[
s_{ji}^k = x_j^k-y_i^k, \quad \mathcal I_{k,j}=\{i: s_{ji}^k\in\calS\}, \quad N_{\mathrm{in}}(k,j)=|\mathcal I_{k,j}|.
\]
Since the in-support points $s_{ji}^k$ are uniformly distributed on $\calS$, we have
\[
R_\phi[u_k](x_j^k) =  \int_{\calX_u} \phi(x_j^k-y)\,u_k(y)\,dy \approx \frac{|\calS|}{N_{\mathrm{in}}(k,j)}\sum_{i\in \mathcal I_{k,j}} \phi(s_{ji}^k)\,u_k(y_i^k) 
\]
with the convention that the right-hand side is zero if $N_{\mathrm{in}}(k,j)=0$. This approximates the operator by averaging over those sampled input points inside the kernel support, so the Monte Carlo error depends on the local count $N_{\mathrm{in}}(k,j)$ rather than on the total number $J_u$ of sampled input locations.

To assemble the arrays, we partition $\calS$ into $n_s$ fixed Cartesian cells of equal volume $q=|\calS|/n_s$ with centers $\{s_\ell\}_{\ell=1}^{n_s}$. Let $\mathsf{bin}(s)$ denote the index of the cell containing $s$. Replacing $\phi(s_{ji}^k)$ by $\phi(s_\ell)$ whenever $\mathsf{bin}(s_{ji}^k)=\ell$ yields a row of the forward matrix $\bg\in\R^{n_0J\times n_s}$ with entries
\[
\bg_{kj}(\ell) = \frac{|\calS|}{N_{\mathrm{in}}(k,j)}\sum_{i\in \mathcal I_{k,j}:\, \mathsf{bin}(s_{ji}^k)=\ell} u_k(y_i^k), \quad \ell=1,\dots,n_s, 
\]
and we set $\bg_{kj}=\mathbf{0}$ if $N_{\mathrm{in}}(k,j)=0$. 

We estimate the exploration density separately by a weighted histogram (a kernel density estimator with a box kernel),
\[
\widetilde{\rho}_\ell = \sum_{k=1}^{n_0}\sum_{j=1}^{J}\sum_{i\in \mathcal I_{k,j}:\, \mathsf{bin}(s_{ji}^k)=\ell}|u_k(y_i^k)|^2, \quad
\rho_\ell = \frac{\widetilde{\rho}_\ell}{q\sum_{l=1}^{n_s}\widetilde{\rho}_l}.
\]
Since $\bg$ already includes the integration weights, the piecewise constant feature values are $\bg/q$. With $\brho_{_D}=(\rho_\ell)_{\ell=1}^{n_s}$, the remaining arrays are assembled as
\[
\bG_{_D} = \frac{1}{n_0Jq^2}\bg^\top \bg, \quad
\overline{\bG}_{_D}(\ell,\ell') = \frac{\bG_{_D}(\ell,\ell')}{\rho_\ell\rho_{\ell'}}\one_{\{\rho_\ell\rho_{\ell'}>0\}}, \quad
\bxi = \bg\overline{\bG}_{_D}, \quad
\bSigma_{_D}=\bg\bxi^\top,
\]
where $\brho_{_D}$ is generally not proportional to the diagonal of $\bG_{_D}$ since squaring and summing over a cell do not commute.

Write
\[
\widetilde{\bg}=
\begin{cases}
|\Delta s|\,\bg, & \text{uniform-grid case},\\
\bg, & \text{random-location case}.
\end{cases}
\]
Then in both cases one has $\bxi=\widetilde{\bg}\,\overline{\bG}_{_D}$ and $\bSigma_{_D}=\widetilde{\bg}\,\bxi^\top$. The discrete data are summarized by the four arrays $(\bg,\bxi,\bSigma_{_D},\bf)$.

%------------------------------------------------------------
\subsection{Divide-and-conquer GCV }\label{sec:dgcv-impl}
Before introducing the dGCV method, we first describe the \textsf{GCV} method for estimating $\lambda$ using the full dataset. It has been shown in \cite{LL25} that the prediction corresponding to $\mathbf{f}$ with $\widehat{\phi}_{\lambda}$ equals $\bSigma_{_D}\widehat{\mathbf{c}}_{\lambda}$. Therefore, using $\mathbf{f}-\bSigma_{_D}\widehat{\mathbf{c}}_{\lambda}=
 (\mathbf{I}_{n_0J}-\bSigma_{_D}\bSigma_{_{D,\lambda}})\mathbf{f}$,
where $\bSigma_{_{D,\lambda}}=(\bSigma_{_D}+n_0J \lambda \mathbf{I}_{n_0J})^{-1}$, we obtain the GCV function:
\begin{equation}
  \mathrm{GCV}(\lambda)=\frac{\|(\mathbf{I}_{n_0J}-\bSigma_{_D}\bSigma_{_{D,\lambda}})\mathbf{f}\|_{2}^{2}}{(n_0J-\mathrm{Tr}(\bSigma_{_D}\bSigma_{_{D,\lambda}}))^2}.
\end{equation}
The optimal $\lambda$ is estimated as the minimizer of $\mathrm{GCV}(\lambda)$. This approach has an $O(n_0^2J^2)$ storage cost and an $O(n_0^3J^3)$ computational cost if we first form $\bSigma_{_D}$ explicitly and then compute the GCV function based on the eigenvalue decomposition of $\bSigma_{_D}$. If $n_0J \gg n_s$, instead of computing the eigenvalue decomposition of $\bSigma_{_D}$, for each given $\lambda$ we use the Woodbury formula to compute 
\begin{align}
    \begin{split}
    \bSigma_{_{D,\lambda}}\mathbf{f}
    &= (\widetilde{\mathbf{g}}\bxi^\top+n_0J\lambda\mathbf{I}_{n_0J})^{-1}\mathbf{f} \\
    &= (n_0J\lambda)^{-1}\mathbf{f}-(n_0J\lambda)^{-2}\widetilde{\mathbf{g}}[\mathbf{I}_{n_s}+(n_0J\lambda)^{-1}\bxi^{\top}\widetilde{\mathbf{g}}]^{-1}(\bxi^{\top}\mathbf{f}) 
    \end{split}
\end{align}
and 
\begin{align}
    \begin{split}
    & \quad \  \mathrm{Tr}(\bSigma_{_D}\bSigma_{_{D,\lambda}}) 
    = \mathrm{Tr}\left(\bxi^\top\bSigma_{_{D,\lambda}}\widetilde{\mathbf{g}}\right) \\
    &= (n_0J\lambda)^{-1}\mathrm{Tr}\left(\bxi^{\top}\widetilde{\mathbf{g}}\right) - (n_0J\lambda)^{-2}\mathrm{Tr}\left(\bxi^{\top}\widetilde{\mathbf{g}}(\mathbf{I}_{n_s}+(n_0J\lambda)^{-1}\bxi^{\top}\widetilde{\mathbf{g}})^{-1}(\bxi^{\top}\widetilde{\mathbf{g}})\right) .
    \end{split}
\end{align}
This modified GCV implementation is abbreviated as \textsf{GCV-md}. We precompute and store $\bxi^{\top}\widetilde{\mathbf{g}} \in \mathbb{R}^{n_s\times n_s}$ and $\bxi^{\top}\mathbf{f} \in \mathbb{R}^{n_s}$ at a one-time cost of $O(Nn_s^2)$ with $N=n_0 J$, so that they can be reused across all candidate values of $\lambda$. The evaluation of the above equations for all $\lambda$-candidates is less significant when $n_s \ll N$, yielding an overall computational cost of $O(Nn_s^2)$. Together with $\widetilde{\mathbf{g}}$, $\bxi$, and $\mathbf{f}$, the storage cost is $O(Nn_s)$.

For the \textsf{dGCV} method, suppose the whole dataset is partitioned as \eqref{partition1}, with each subset containing $n=n_0/m$ input--output pairs. Correspondingly, the observation $\mathbf{f}$ is partitioned as $\mathbf{f}=(\mathbf{f}_{1}^{\top},\dots,\mathbf{f}_{m}^{\top})^{\top}$ with $\mathbf{f}_i\in\mathbb{R}^{nJ}$, and the basis functions $\{\xi_{kj}\}_{k,j=1}^{n_0,J}$ are partitioned as $\{\xi_{kj}\}_{k,j=1}^{n_0,J} = \bigcup_{i=1}^{m} \{\xi_{kj}, j=1,\dots,J\}_{k=(i-1)n+1}^{in}.$ 
The matrix $\bSigma_{_D}$ is correspondingly partitioned into the block matrix $\bSigma_{_D}=(\bSigma_{ij})_{1\leq i,j\leq m}$ with $\bSigma_{ij}\in\mathbb{R}^{nJ\times nJ}$.
By \Cref{thm:Finite-rep}, the estimator from the subset $\mathcal{D}_i$ is
$\widehat{\phi}_{i,\lambda} = \sum_{l=(i-1)n+1}^{in}\sum_{j=1}^{J}\widehat{c}_{lj}^{(i)}\xi_{lj}$,
where $\mathbf{c}_{\lambda}^{(i)}=(\widehat{c}_{lj}^{(i)})\in\mathbb{R}^{nJ}$ has the expression 
\begin{equation}\label{regu_c}
    \mathbf{c}_{\lambda}^{(i)} = \bSigma_{\lambda}^{(i)}\mathbf{f}_i, \quad 
    \bSigma_{\lambda}^{(i)}:= (\bSigma_{ii}+nJ\lambda\mathbf{I}_{nJ})^{-1}. 
\end{equation}
Corresponding to the dataset $\mathcal{D}_i$, write 
\begin{align*}
	& \mathbf{u}_i=(u_{(i-1)n+1}(x_1),\dots,u_{(i-1)n+1}(x_J),\dots,u_{in}(x_1),\dots,u_{in}(x_J))^{\top}, \\
	& \widehat{\phi}_{l,\lambda}(\mathbf{u}_i)=(R_{\widehat{\phi}_{l,\lambda}}[u_{(i-1)n+1}](x_1),\dots,R_{\widehat{\phi}_{l,\lambda}}[u_{(i-1)n+1}](x_J),\dots,R_{\widehat{\phi}_{l,\lambda}}[u_{in}](x_1),\dots,R_{\widehat{\phi}_{l,\lambda}}[u_{in}](x_J))^{\top}.
\end{align*}
By the reproducing property $\innerp{\xi_{kj},\phi}_{H_{\Gbar}}=R_{\phi}[u_k](x_j)$, we have
\begin{align*}
    R_{\widehat{\phi}_{i,\lambda}}[u_k](x_j)
    &= \sum_{l=(i-1)n+1}^{in}\sum_{t=1}^{J}\widehat{c}_{lt}^{(i)}R_{\xi_{lt}}[u_k](x_j)
    = \sum_{l=(i-1)n+1}^{in}\sum_{t=1}^{J} \widehat{c}_{lt}^{(i)}\innerp{\xi_{kj},\xi_{lt}}_{H_{\Gbar}},
\end{align*}
and thus the prediction corresponding to $\mathbf{f}_l$ with $\overline{\phi}_{\lambda}$ is
\begin{equation}\label{fi_est1}
  \widehat{\mathbf{f}}_l
  = \frac{1}{m}\sum_{i=1}^{m} \widehat{\phi}_{i,\lambda}(\mathbf{u}_l)
  = \frac{1}{m}\sum_{i=1}^{m} \bSigma_{li}\mathbf{c}_{\lambda}^{(i)}
  =\frac{1}{m}\sum_{i=1}^{m}\bSigma_{li}\bSigma_{\lambda}^{(i)}\mathbf{f}_i .
\end{equation}
Consequently, the prediction corresponding to $\mathbf{f}$ is 
 \begin{equation}\label{f_predict}
   \widehat{\mathbf{f}} = (\widehat{\mathbf{f}}_{1}^{\top},\dots,\widehat{\mathbf{f}}_{m}^{\top})^{\top} = 
   \frac{1}{m}\bSigma_{_D}\begin{pmatrix}
     \bSigma_{\lambda}^{(1)} & & \\
      & \ddots & \\
      & & \bSigma_{\lambda}^{(m)}
   \end{pmatrix}\mathbf{f} =: \frac{1}{m}\bSigma_{_D}\bSigma_{\lambda}\mathbf{f} .
 \end{equation}
This leads to the following dGCV function:
\begin{equation}
  \mathrm{dGCV}(\lambda) = \frac{\|\mathbf{f}-\widehat{\mathbf{f}}\|_{2}^{2}}{\left(\mathrm{Tr}(\mathbf{I}_{n_0J}-\frac{1}{m}\bSigma_{_D}\bSigma_{\lambda})\right)^2}
  = \frac{\|\mathbf{f}-\frac{1}{m}\bSigma_{_D}\bSigma_{\lambda}\mathbf{f}\|_{2}^{2}}{\left(n_0J-\frac{1}{m}\sum_{k=1}^{m}\mathrm{Tr}(\bSigma_{kk}\bSigma_{\lambda}^{(k)})\right)^2} .
\end{equation}
The optimal $\lambda$ is estimated as the minimizer of $\mathrm{dGCV}(\lambda)$. 

In the implementation, we compute the eigenvalue decompositions of $\{\bSigma_{11},\dots,\bSigma_{mm}\}$ to get $\{\bSigma_{\lambda}^{(1)},\dots,\bSigma_{\lambda}^{(m)}\}$ and then compute the dGCV function, which requires $O((n_0J/m)^3\cdot m)=O(N^3/m^2)$ floating operations and $O((n_0J/m)^2\cdot m)=O(N^2/m)$ storage. 

If $n_s$ is relatively small, we use the positive semidefinite factorization $\overline{\bG}_{_D}=\mathbf{L}\mathbf{L}^\top$ with $\mathbf{L}\in\R^{n_s\times p}$. As in section \ref{sec:disc-uniform}, zero exploration density gives zero rows and columns in $\overline{\bG}_{_D}$. When Cholesky factorization fails, we retain the $p$ eigenpairs above a numerical tolerance and use the resulting truncated kernel throughout. For each block $i$, we form $\bB_i = \widetilde{\bg}^{(i)} \mathbf{L} \in\R^{nJ\times p}$, where $\widetilde{\bg}^{(i)}$ is the block corresponding to $\mathcal{D}_i$. We compute the thin SVD $\bB_i = \mathbf{P}_i\mathbf{S}_i\mathbf{Q}_i^\top$ with $r := \min(nJ,p)$ singular values $\mathbf{s}_i=(s_{i1},\dots,s_{ir})^{\top}$ ($\mathbf{S}_i=\mathrm{diag}(\mathbf{s}_i)$) and the auxiliary quantities $\boldsymbol{\alpha}_i := \mathbf{P}_i^\top \mathbf{f}_i$ and $\mathbf{M}_i := \mathbf{L}\mathbf{Q}_i$. For any $\lambda$ we can obtain that
\begin{equation}\label{eq:dgcv-svd-lambda}
    \bxi_i^\top \mathbf{c}_\lambda^{(i)} \,=\, \mathbf{M}_i\left(\tfrac{\mathbf{s}_i}{\mathbf{s}_i^2+nJ\lambda}\odot\boldsymbol{\alpha}_i\right),\quad
    \mathrm{Tr}\left(\bSigma_{ii}\bSigma_\lambda^{(i)}\right) = \sum_{j=1}^{r} \tfrac{s_{ij}^2}{s_{ij}^2+nJ\lambda},
\end{equation}
where $\odot$ is the Hadamard product. Write $\widehat{\mathbf{f}} = \widetilde{\mathbf{g}}\mathbf{z}_{\lambda}$ with $\mathbf{z}_{\lambda}=\frac{1}{m}\bxi^{\top}\bSigma_{\lambda}\mathbf{f}=\frac{1}{m}\sum_{i=1}^{m}\bxi_i^\top \mathbf{c}_\lambda^{(i)}$. The residual can be evaluated using the thin QR factorization $[\widetilde{\bg},\mathbf f]=\mathbf Q[\mathbf R,\mathbf b]$, which gives $\|\mathbf f-\widehat{\mathbf f}\|_2^2=\|\mathbf b-\mathbf R\mathbf z_\lambda\|_2^2$. For $N\geq n_s$, the precomputation costs $O(Nn_s^2)$. We store $\mathbf R$, $\mathbf b$ and the factors $\{\mathbf{M}_i,\mathbf{s}_i,\boldsymbol{\alpha}_i\}_{i=1}^m$, with peak storage $O(Nn_s)$. For each $\lambda$, computing $\mathbf z_\lambda$ by \eqref{eq:dgcv-svd-lambda} and evaluating the residual cost $O(mn_sr)$ and $O(n_s^2)$, respectively. This modified implementation is abbreviated as \textsf{dGCV-md}.

\paragraph{Comparison of the computational complexity.}
With $N=n_0J$ as the dominant parameter, \Cref{tab:comp} summarizes the leading-order storage and computational costs of the four implementations. Between the two observation-space methods, \textsf{dGCV} reduces the storage of \textsf{GCV} by a factor of $m$ and the computation by a factor of $m^2$. For full-data and divide-and-conquer Tikhonov regularization, the compressed variants \textsf{GCV-md} and \textsf{dGCV-md} outperform \textsf{GCV} and \textsf{dGCV}, respectively, reducing storage and computation to linear scaling in $N$ ($O(Nn_s)$ and $O(Nn_s^2)$). While this reduction is driven by the \textsf{-md} compression when $n_s$ is fixed, the divide-and-conquer framework remains essential because $n_s$ discretizes the theoretically infinite-dimensional kernel domain $\calS$. In \Cref{sec5}, treating the discretized model with a moderate $n_s$ as the exact model (which also isolates statistical error from spatial discretization error), we use \textsf{dGCV-md} to study empirical error decay and the effect of partitioning over the tested sample sizes.

\begin{table}[htb]
  \centering
  \caption{Storage and computation costs for the GCV/dGCV implementations of Tikhonov regularization, where $N=n_0J$ is the dominant parameter.}\label{tab:comp}
  {\renewcommand{\arraystretch}{1.5}\footnotesize
  \begin{tabular}{ l | l | l | l | l  }
    \toprule \hline 
    Method  & \textsf{GCV} & \textsf{GCV-md}  & \textsf{dGCV}  & \textsf{dGCV-md} \\ \hline  
    Storage & $O(N^2)$ & $O(Nn_s)$  & $O(N^2/m)$  & $O(Nn_s)$ \\ \hline 
    Computation   & $O(N^3)$ & $O(Nn_s^2)$ & $O(N^3/m^2)$  & $O(Nn_s^2)$ \\ \hline
    \bottomrule 
  \end{tabular}}
\end{table}

%%----------------------------------------------
%%----------------------------------------------
%%----------------------------------------------
\section{Numerical experiments}\label{sec5}
We evaluate the practical DC-Tikhonov estimator with \textsf{dGCV-md}, focusing on reconstruction accuracy as the sample size $n_0$ increases and on its sensitivity to the number of groups $m$. We consider the three operators of Examples \ref{example:IntOpt}--\ref{example:aggregation} with data on a uniform grid (\S\ref{sec:numer-setup}--\S\ref{sec:numer-groups}) and the integral operator with random spatial locations in dimensions $d=1,2$ (\S\ref{sec:numer-random}).

\paragraph*{The discretized model as the exact model.}
Throughout this section we disregard the spatial discretization error to focus on the statistical error of the estimator: the discretized model of \S\ref{sec:disc-uniform} is taken as the ``continuous'' model. That is, the unknown kernel is identified with its values $\bphi_*=(\phi_*(s_l))_{l=1}^{n_s}$ on the mesh, and the noise-free outputs are generated by the same forward map that the estimator uses,
\begin{equation}\label{eq:discrete-model}
 \mathbf f=\widetilde{\bg}\,\bphi_*+\bepsilon,\quad \bepsilon\sim\mathcal N(\mathbf 0,\sigma_\epsilon^2\mathbf I_{n_0J}),
\end{equation}
with $\widetilde{\bg}=|\Delta s|\,\bg$ on the uniform grid and $\widetilde{\bg}=\bg$ in the random-location case. Equivalently, the functions $g_{kj}$ are replaced by their piecewise-constant approximations $\widehat g_{kj}$ in \S\ref{sec:disc-uniform}, and all the objects of \Cref{sec2,sec3} are defined for this model: the exploration measure $\rho$ has a piecewise-constant density, the automatic kernel $\Gbar$ and the operator $\LGbar$ act on the $n_s$-dimensional space of piecewise-constant functions, and $\LGbar$ has at most $n_s$ positive eigenvalues. The estimation error is measured in the $L^2_\rho$ norm of the model,
\begin{equation}\label{eq:relL2rho}
 e(\widehat\phi):=\frac{\|\widehat\phi-\phi_*\|_{L^2_\rho}}{\|\phi_*\|_{L^2_\rho}}
 =\Bigl(\frac{\sum_{l}\rho_l\,|\widehat\phi(s_l)-\phi_*(s_l)|^2}{\sum_{l}\rho_l\,|\phi_*(s_l)|^2}\Bigr)^{1/2},
\end{equation}
where $\rho_l$ is the exploration density at $s_l$. In the uniform-grid tests, it is approximated using the full pool of input functions within each seed and held fixed across comparisons in $n_0$ and $m$; in the random-location tests, we use the uniform density. The exploration density is also uniform for the integral operator on the uniform grid.

Since this model has fixed finite dimension, the parametric error-norm order $n_0^{-1/2}$ provides an additional reference for stable estimation of the identifiable component. Its applicability depends on regularization and on having sufficient information within each group. We test both $J=65>n_s$ and $J=9<n_s$, where the latter imitates the underdetermined regime and is closer to the theoretical setting in Section \ref{sec3}.

\paragraph*{Estimator and statistics.} The estimator is computed by the algorithm of \Cref{sec4}: the empirical regression matrices and vectors are built from the $n_0$ training functions in $m$ groups, and $\lambda$ is selected by minimizing $\mathrm{dGCV}(\lambda)$ over $K$ logarithmically spaced candidates with \textsf{dGCV-md}. For $m=1$, the criterion reduces to GCV, evaluated with the same SVD-based implementation. Every configuration is repeated over 10 or 20 independent seeds; each seed regenerates the input functions and the noise, and within a seed the fits with different $n_0$ use nested subsets of the same functions, so that all comparisons across $n_0$ and $m$ are paired.

The figures show medians over the seeds, with interquartile bands for the undivided and most strongly partitioned estimators. These medians describe typical reconstruction accuracy. \Cref{thm:rate_1phi*} bounds the expected squared error for the estimator using the RKHS defined by the distribution of the inputs and observation locations, with theoretically prescribed regularization parameter. Here, the RKHS is empirical, regularization is selected by dGCV, and the models have fixed finite dimension. We therefore use the theoretical orders as reference slopes over the tested sample sizes. These comparisons describe the observed numerical behavior and do not establish the theorem's asymptotic expected-risk rates.

%%%%%%%%%%%%%%%%%%%
\subsection{Setting on a uniform grid}\label{sec:numer-setup}
\paragraph*{Inputs and the spectrum.} The input functions are random trigonometric polynomials
\begin{equation}\label{eq:num-inputs}
v_k(y)=\sum_{i=1}^{31} i^{-1}\bigl(A_{ki}\cos(2\pi i y)+B_{ki}\sin(2\pi i y)\bigr),\quad A_{ki},B_{ki}\stackrel{\rm iid}{\sim}\mathrm{Unif}[-1,1],
\end{equation}
with $u_k=v_k$ for the integral and nonlocal operators and $u_k=1+v_k/(4\sum_{i\le 31}i^{-1})\in[\tfrac12,\tfrac32]$ for the aggregation operator, in which case the derivatives in $g[u]$ are evaluated exactly. The kernel mesh is $s_l=l/64$, $n_s=64$, and the outputs are observed at $J$ equally spaced points $x_j=(j-1)/(J-1)$ of $[0,1]$. Thus $\calS=\calX=[0,1]$; the inputs are defined on $[-1,2]$ so that $u_k(x-s)$ and $u_k(x+s)$ are available.

The three operators have different finite-dimensional spectra; their derivations are given in \Cref{app:B}. For the integral operator, the exploration density is uniform and the $62$ positive eigenvalues are $\lambda_{2i-1}=\lambda_{2i}=i^{-2}/6$, $i=1,\ldots,31$, giving the finite-dimensional analogue of polynomial spectral decay with $r=1$. The nonlocal operator has $31$ positive eigenvalues, which numerically decrease from $2.24$ to $4.5\times10^{-4}$, approximately as $k^{-2.5}$ over the resolved range. The aggregation operator also has $31$ positive eigenvalues, all in $[0.097,0.103]$ for both observation grids.

\paragraph*{True kernels and reference orders.} We use the following kernels:
\begin{align*}
\phi_1(s)&=\sin(2\pi s)\quad\text{(integral and aggregation operators)},\\
\phi_2(s)&=1-4|s-\tfrac12|\quad\text{(integral operator)},\quad
\phi_3(s)=1-\cos(2\pi s)\quad\text{(nonlocal operator)}.
\end{align*}
For the integral operator, $\phi_1$ is a leading eigenfunction of $\LGbar$ and hence belongs to $H^\beta_\rho$ for every $\beta$. Substituting $\beta=4$ and $r=1$ into the theoretical bound gives the saturation reference $n_0^{-8/11}$ for mean squared error, corresponding to a slope of $-4/11\approx-0.36$ on the error-norm scale; see Remark~\ref{rmk:saturation}. This source-class bound does not specify an exact decay rate. The triangle kernel $\phi_2$ has a kink at $s=\tfrac12$ and Fourier cosine coefficients $-8/(\pi^2i^2)$ at odd $i$, so that in the corresponding untruncated Fourier model $\|\phi_2\|_{H^\beta_\rho}^2=\sum_k\lambda_k^{-\beta}\theta_k^2\asymp \sum_i i^{2\beta-4}$ is finite for $\beta<3/2$: it is a rough target that belongs to $H_\Gbar=H^1_\rho$ but not to $H^\beta_\rho$ with $\beta\geq3/2$ (in the discretized model, these norms are finite but grow rapidly with $\beta$: $2.5$, $15$, $3.9\times10^2$ and $5.4\times10^{9}$ for $\beta=1,\tfrac32,2,4$). Letting $\beta\uparrow3/2$ with $r=1$ gives the limiting reference slope $-1/4$ on the error-norm scale. The endpoint $\beta=3/2$ is excluded, so this limiting slope is not a proved endpoint rate.  On the mesh, $\phi_2$ lies in the span of the $62$ features, so no part of it is unidentifiable.

For the nonlocal operator, $\phi_3$ lies in the raw feature span. Normalization by $\dot\rho$ changes the identifiable subspace: its $L^2_\rho$ projection in the discretized model leaves a relative residual of about $0.08\%$, negligible compared with the errors observed here.

The aggregation operator has a nearly flat spectrum, giving a well-conditioned $31$-parameter problem. We use the parametric root mean squared error order $n_0^{-1/2}$ as a reference.

\paragraph*{Observations and the range of sample size.} The noise-free outputs are the Riemann sums \eqref{eq:discrete-model}. As a diagnostic we also computed the outputs of the continuum operator by composite Gauss--Legendre quadrature, which differ from the Riemann sums by a relative amount below $10^{-15}$ for the periodic kernels $\phi_1,\phi_3$ and by $9\times10^{-4}$ for $\phi_2$ (such a discrepancy would be invisible at the noise level below but is excluded here by construction).

The noise is i.i.d.\ Gaussian with standard deviation equal to one half of the root mean square of the noise-free outputs, i.e., a signal-to-noise ratio of $2$. We consider two observation grids:
\begin{itemize}
    \item $J=65$, \emph{dense}: the $65$ shifted copies of a single input already span all $62$ features;
    \item  $J=9$, \emph{sparse}: a single function provides only $9$ scalar observations for up to $62$ unknown coefficients.
\end{itemize}
The sample sizes are $n_0\in\{2^2,\dots,2^{12}\}$ for $J=65$ and $n_0\in\{2^2,\dots,2^{14}\}$ for $J=9$. For every $n_0$ the numbers of groups are the fixed values $m\in\{1,4,16,64\}$ with $m\leq n_0$, the sublinear schedule $m=\sqrt{n_0}$ (for even powers of two), and the linear schedules $m=n_0/16$, $n_0/4$ and $n_0$, which keep $16$, $4$ and $1$ function(s) per group.

The dGCV search uses $K=160$ logarithmically spaced values of the effective ridge $n_0J\lambda/m$ between $100\epsilon_{\rm mach}s_{\max}^2$ and $s_{\max}^2$, where $s_{\max}$ is the largest singular value of the blocks $\bB_i$ in \S\ref{sec:dgcv-impl}, refined by a one-dimensional search between the neighbours of the grid minimizer. Each configuration is repeated over $20$ seeds.

%%%%%%%%%%%%%%%%%%%
\subsection{Convergence in $n_0$}\label{sec:numer-conv}
\begin{figure}[htb]
\centering
\includegraphics[width=\linewidth]{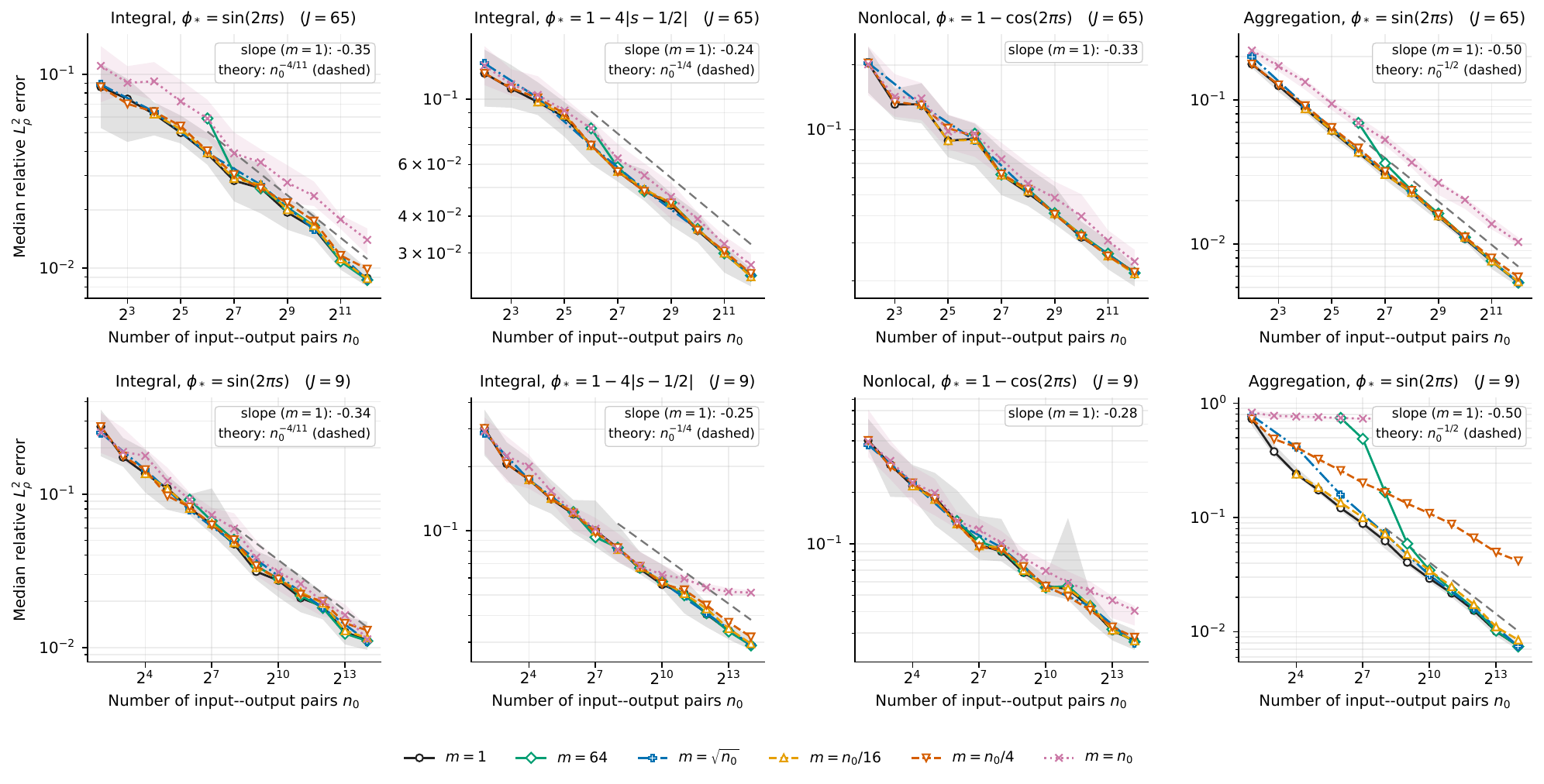}
\caption{Convergence in $n_0$ on the uniform grid with $J=65$ (top) and $J=9$ (bottom) observations per function: median relative $L^2_\rho$ error \eqref{eq:relL2rho} over $20$ seeds for the fixed numbers of groups $m=1$ and $m=64$, the sublinear schedule $m=\sqrt{n_0}$, and the linear schedules $m=n_0/16$, $n_0/4$ and $n_0$. Shaded bands are interquartile ranges for $m=1$ and $m=n_0$. The box gives the slope of the $m=1$ curve fitted over $n_0\geq64$ (top) and $n_0\geq256$ (bottom); dashed lines show the saturation and limiting-smoothness references for the integral kernels and the parametric reference for aggregation (\S\ref{sec:numer-setup}).}
\label{fig:uniform-conv}
\end{figure}

\Cref{fig:uniform-conv} shows decreasing reconstruction errors for the estimators on both observation grids. The dense grid achieves comparable accuracy with fewer input functions, reflecting the additional information in each function's observations. Here the noise level is fixed relative to the signal for each grid, whereas the theorem uses noise variance $J\sigma^2$ and counts independent input functions; comparisons across the two grids should therefore be distinguished from convergence in $n_0$ at fixed $J$.

\paragraph*{Empirical slopes.} Over the fitted sample-size ranges in \Cref{fig:uniform-conv}, the median-error slopes for the sine kernel are $-0.35$ and $-0.34$ ($J=65$ and $J=9$), close to the saturation reference $-4/11$. For the triangle kernel, the slopes $-0.24$ and $-0.25$ are close to the limiting reference $-1/4$. The source conditions underlying these references are discussed in \S\ref{sec:numer-setup}. The aggregation example exhibits decay close to the finite-dimensional benchmark $n_0^{-1/2}$; its nearly flat spectrum is accompanied by weak regularization selected by dGCV and an effective dimension close to the full rank. The nonlocal example has an intermediate fitted slope. 

The comparisons concern the fitted slopes of median errors over the displayed ranges; they differ from the expected squared-error bounds of \Cref{thm:rate_1phi*}, as discussed at the beginning of this section. 

\paragraph*{Means and medians.} At small sample sizes, dGCV occasionally selects a nearly vanishing regularization parameter and produces large reconstruction errors. Such outliers inflate the mean, so we report the medians and interquartile bands in the figures. They can persist longer for the sparse-grid nonlocal problem, but the means and medians are close at the largest sample sizes.

%%%%%%%%%%%%%%%%%%%
\subsection{Effects of the number of groups}\label{sec:numer-groups}
\begin{figure}[htb]
\centering
\includegraphics[width=\linewidth]{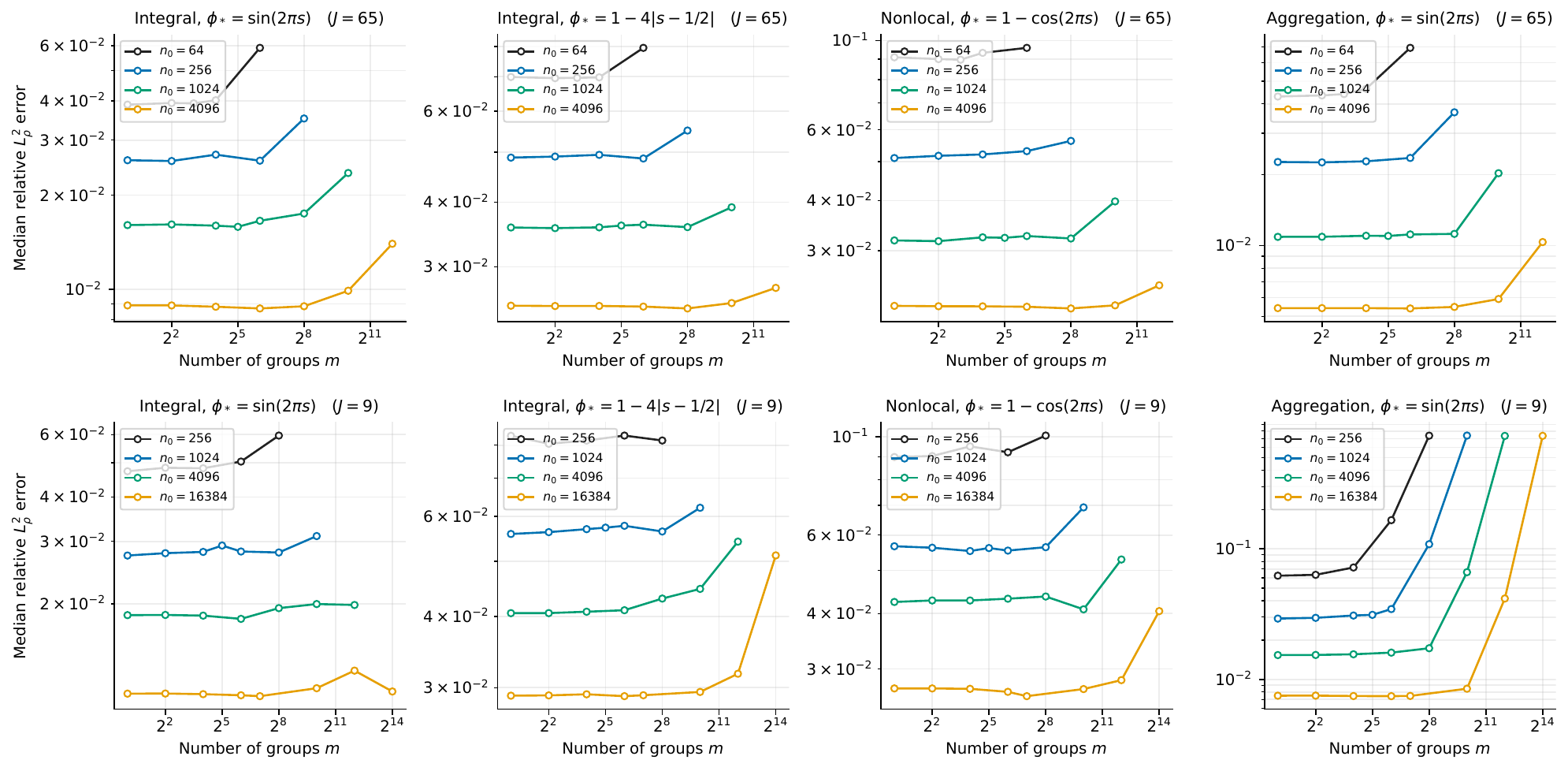}
\caption{Dependence on the number of groups at fixed $n_0$, on the uniform grid with $J=65$ (top) and $J=9$ (bottom): median relative $L^2_\rho$ error over $20$ seeds against $m$, for four sample sizes. The rightmost point of each curve is $m=n_0$, one function per group. Over the tested range, moderate partitioning preserves accuracy, while small groups can lose accuracy, especially on the sparse grid. The result depends on the spectrum, the true kernel and the conditioning of the local observation matrices.}
\label{fig:uniform-groups}
\end{figure}

\Cref{fig:uniform-groups} shows that the errors are nearly constant for moderate numbers of groups and generally increase when $m$ is large. Also, as $n_0$ increases, the curves move downward and the nearly flat portion extends to larger $m$. The increase is modest on the dense grid and more pronounced on the sparse grid, especially for the aggregation operator. The smooth integral kernel $\phi_1$ is the least sensitive on the sparse grid: at the largest sample sizes, its error changes little even with one function per group. The triangle kernel $\phi_2$ and the nonlocal kernel $\phi_3$ show a clearer increase at large $m$.

\Cref{fig:uniform-conv} shows the corresponding behaviour as $n_0$ grows. Fixed partition counts and $m=\sqrt{n_0}$ approach the undivided estimator's curve. On the dense grid, the curves continue to decrease even for $m=n_0$. On the sparse grid, this extreme partition gives a nearly flat curve for aggregation and slower decay for the triangle and nonlocal kernels, while the smooth integral kernel remains close to the undivided estimator.

\paragraph*{Role of the spectrum and the true kernel.} These differences can be understood from the spectra and targets described in \S\ref{sec:numer-setup}. For the integral operator, the eigenvalues decay with frequency, and $\phi_1(s)=\sin(2\pi s)$ is a leading eigenfunction. The RKHS penalty therefore favors the direction containing the target over directions with small eigenvalues, allowing useful reconstruction even from small groups. The triangle kernel instead has coefficients at many odd frequencies, including weakly observed directions. Similarly, the nonlocal kernel $\phi_3$ is a single raw feature but is not a single eigenfunction of the normalized operator $\LGbar$. Recovering these targets requires resolving additional spectral directions, which explains their greater sensitivity to small groups on the sparse grid.

The aggregation example uses the same sine target as the integral example, but its spectrum is nearly flat. The penalty consequently gives no strong preference to the target over the other directions in the identifiable space. With $J=9$ and one function per group, a local fit cannot resolve this $31$-dimensional space; averaging such fits can reduce fluctuations while leaving a reconstruction bias. This explains the persistent aggregation plateau in \Cref{fig:uniform-conv}. On the dense grid, a single input already supplies enough spatial observations to span the feature space, so this loss of local information is much less severe. Thus the effect of partitioning depends on both the spectrum and the target's position within it, as well as the number of observations supplied by each input.

In summary, the number of groups affects the estimator through the amount of information in each group, which also depends on the dense and sparse grids. The dense and sparse grids make this dependence visible. Moderate partitioning preserves accuracy, while small groups can lose accuracy, especially on the sparse grid. The result depends on the spectrum, the true kernel and the conditioning of the local observation matrices.  
%
%
%
%%%%%%%%%%%%%%%%%%%

%%%%%%%%%%%%%%%%%%%
\subsection{Integral operator with random spatial locations}\label{sec:numer-random}
We now test the random-location implementation of \S\ref{sec:disc-uniform} for the integral operator in dimensions $d=1,2$, with $\calS=[0,1]^d$, $\calX_u=[-2,2]^d$ and $\calX_{\mathrm{obs}}=[-1,2]^d$. For each function, $J_u$ input locations are sampled uniformly in $\calX_u$ and $J=24$ output locations uniformly in $\calX_{\mathrm{obs}}$, with $J_u=2048$ for $d=1$ and $J_u=4096$ for $d=2$, so that on average $512$ and $256$ sampled input locations fall in the support of the kernel for each output location. As stated in \S\ref{sec:disc-uniform} and in accordance with the convention of this section, the Monte Carlo sum over the in-support input locations is taken as the exact operator: the array $\bg$ is assembled on $n_s$ equal cells of $\calS$ ($n_s=64$ for $d=1$ and $n_s=16\times16$ for $d=2$, with the cell centers as mesh points), the exploration weight $\brho_{_D}$ is the normalized histogram of the squared input values over the cells (the weighted kernel density estimator of \S\ref{sec:disc-uniform} with the box kernel of the cells), and the noise-free outputs are $\bg\bphi_*$ as in \eqref{eq:discrete-model}.

The inputs are stationary random Fourier series
\[
 u(y)=\sum_{k\in\mathcal K_{d,w}} c_k\bigl(A_k\cos(2\pi k\cdot y)+B_k\sin(2\pi k\cdot y)\bigr),\quad A_k,B_k\stackrel{\rm iid}{\sim}\mathcal N(0,1),\ B_0=0,
\]
where $\mathcal K_{d,w}$ contains the zero frequency and one representative of each pair $\{k,-k\}$ of nonzero integer vectors in $\{-w,\dots,w\}^d$, and $c_k\propto(1+|k|^2)^{-1/2}$ is normalized so that $\E|u(y)|^2=1$; we take $w=6$ for $d=1$ ($13$ real modes) and $w=4$ for $d=2$ ($81$ real modes). By stationarity the exploration measure of the model is uniform on $\calS$, so the error \eqref{eq:relL2rho} is the relative Euclidean error of the cell values. The true kernel is the mixture of three Gaussians $\phi_*(s)=\sum_{i=1}^3 b_i\exp(-|s-\mu_i|^2/(2a_i^2))$ with $(b_i)=(1,0.8,-0.6)$, $(a_i)=(0.10,0.12,0.09)$, $\mu_1=(0.25,0.35)$, $\mu_2=(0.70,0.55)$ and $\mu_3=(0.55,0.80)$, whose first coordinates define the target for $d=1$. The noise has standard deviation equal to one half of the root mean square of the noise-free outputs, the sample sizes are $n_0\in\{2^4,\dots,2^{11}\}$, the numbers of groups follow the schedules of \S\ref{sec:numer-setup}, the dGCV search uses $K=81$ candidates $\lambda=\lambda_{\rm scale}10^{t}$ with $t$ equally spaced in $[-10,1]$ and $\lambda_{\rm scale}=\max_i s_{i1}^2\,m/(n_0J)$, and each configuration is repeated over ten seeds. 

\begin{figure}[htb]
\centering
\includegraphics[width=0.92\linewidth]{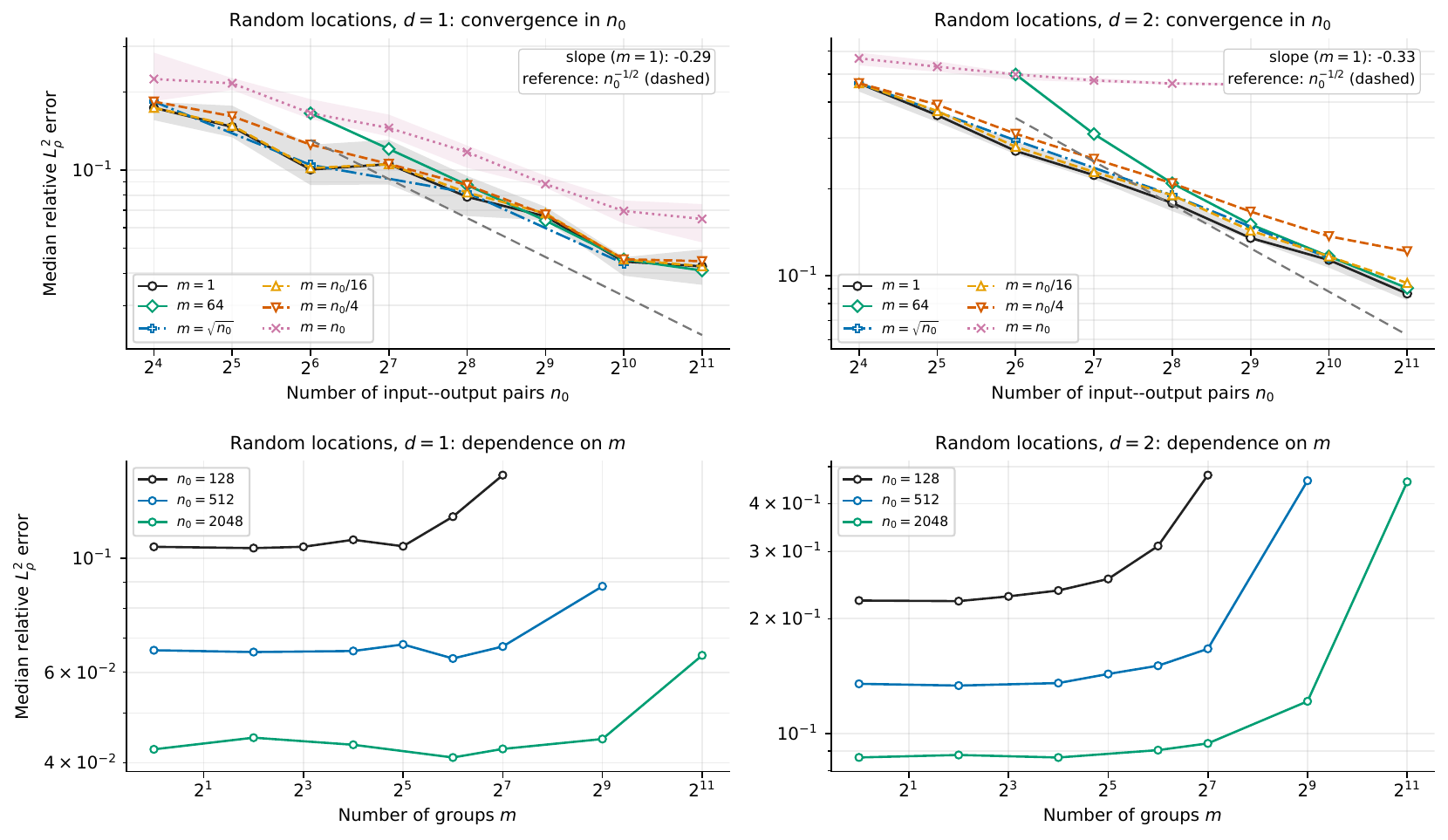}
\caption{Integral operator with random spatial locations, $d=1$ (left) and $d=2$ (right), with the discretized model taken as exact. Top: median relative $L^2_\rho$ error of the cell values over ten seeds against $n_0$ for fixed and growing numbers of groups, with interquartile bands for $m=1$ and $m=n_0$; the box gives the slope of the $m=1$ curve fitted over $n_0\geq64$, and the dashed line shows the parametric error-norm benchmark $n_0^{-1/2}$. Bottom: error against the number of groups at fixed $n_0$.}
\label{fig:random}
\end{figure}

\paragraph*{Reference rates.} Under the assumptions and the choices of $\lambda$ and $m$ in \Cref{thm:rate_1phi*}, the root mean squared error has upper bounds of order $n_0^{-\beta r/(2\beta r+2r+1)}$ and $n_0^{-\beta/[2(\beta+1)]}$ for polynomial and exponential spectral decay, respectively. The fixed Fourier cutoffs and random cell discretization here do not specify such an asymptotic spectral law, and the spatial smoothness of the Gaussian mixture does not determine its source exponent $\beta$. Thus, since a fixed finite-dimensional model is used and the kernel is identifiable, we use the usual parametric benchmark: root mean squared error of order $n_0^{-1/2}$. The dashed line in \Cref{fig:random} shows this benchmark.

\paragraph*{Results.} \Cref{fig:random} shows decreasing kernel errors as $n_0$ grows, with the $d=2$ problem requiring more data for comparable reconstruction accuracy than the $d=1$ case. Since we take the discretized forward map as exact, this excludes a data--model discretization mismatch; no plateau is visible for the $m=1$ estimator over the tested range. The fitted slopes for $m=1$, about $-0.29$ and $-0.33$, are shallower than $-1/2$; and the slopes for moderate $m$ are close to those of the undivided estimator, while the slope for $m=n_0$ is nearly flat when $d=2$. Also, the bottom panel shows that the error is nearly constant for moderate numbers of groups and increases when $m$ is large, with the nearly flat portion extending to larger $m$ as $n_0$ grows.  These patterns agree with the uniform-grid results of \S\ref{sec:numer-groups}. 

%%%%%%%%%%%%%%%%%%%
\paragraph*{Summary of the numerical tests.} The empirical-kernel estimator with dGCV shows decreasing median reconstruction error over the tested sample sizes for the undivided and moderately partitioned fits. In the uniform-grid integral examples, the fitted slopes are close to the theoretical reference slopes, while the flat-spectrum aggregation example exhibits decay close to the parametric benchmark. The random-location examples show slower decay than that benchmark. Fixed and moderately growing partition counts often preserve comparable accuracy over the tested range when the local groups contain sufficient information. Excessively small groups can instead leave a reconstruction bias that averaging does not remove. These findings support choosing $m$ jointly with the local statistical complexity and the available computing resources.

%%-------------------------------------------------------------
\section{Conclusion}\label{sec6}

We have adapted the divide-and-conquer Tikhonov method to the data-adaptive RKHS framework for learning convolution kernels in operators. In the theoretical setting of continuum input data, we have established the minimax convergence rates of \cite{ZWL25} under the spectral and source conditions of \Cref{thm:rate_1phi*}, provided the number of groups grows sufficiently slowly with sample size. For implementation, we have derived a modified divide-and-conquer GCV criterion whose cost is linear in data size and insensitive to the number of groups. This reduces the storage and computational costs from quadratic and cubic, respectively, to linear in the number of observations.  In the numerical experiments, the discretized forward models are taken as exact to focus on the statistical estimation error. The empirical-RKHS estimator with dGCV exhibits decreasing reconstruction errors over the tested sample sizes for the undivided and moderately partitioned fits, with observed slopes close to the theoretical reference orders. Moderate partitioning preserves accuracy in the tested regimes, while excessively small groups can leave a reconstruction bias. These findings characterize the practical estimator's finite-sample behavior.

Our study has two limitations that motivate further work. First, our convergence analysis uses the theoretical reproducing kernel and regularization parameter. The practical estimator uses empirical estimates of the reproducing kernel and selects regularization by dGCV. Extending the guarantees to this estimator requires additional analysis of both the estimated RKHS and the data-driven choice of regularization. Second, the numerical tests take the discretized forward operator as exact and therefore do not assess how spatial approximation and numerical integration affect the convergence rate. For observations generated by the continuum operator, these errors can be amplified by inversion and may slow convergence or produce an error floor at fixed spatial resolution. A further direction is to derive joint error bounds in the sample size and spatial resolution, and to determine how input sampling, quadrature and regularization should be refined together to optimize the recovery of the convolution kernels.

\appendix

\section{Proofs of the technical lemmas}\label{app:A}
This section provides the proofs of the technical lemmas used in \Cref{sec:DC_bias_var_decomp}. Following the proof structure there, we first prove Lemmas~\ref{lem:bias}--\ref{lem:nonlocal}, which control the bias, within-group variance, and negligible projection tail terms. We then prove the naive bound (Lemma~\ref{lem:naive}) and the concentration inequality (Lemma~\ref{lem:concen}) via an intrinsic matrix Bernstein inequality to control the complementary event.

\subsection{Bias, within-group variance, and tail bounds}
\begin{proof}[Proof of Lemma \ref{lem:bias}]
Note that
\[
\|\lambda(\bLambda+\lambda\bLambda^{-1})^{-1}\bLambda^{-1}\btheta^d_*\|^2  = \sum_{k=1}^d \left(\frac{\lambda\lambda_k^{-1}}{\lambda_k+\lambda\lambda_k^{-1}} \theta_k^*\right)^2.
\]
For $0<\beta< 4$, letting $d\to\infty$ yields
\begin{align*}
\sum_{k=1}^\infty \left(\frac{\lambda\lambda_k^{-1}}{\lambda_k+\lambda\lambda_k^{-1}} \theta_k^*\right)^2
    &\leq \sum_{k=1}^\infty \lambda_k^{-\beta}\theta_k^{*2}\sup_{k\geq 1} \frac{\lambda^2}{(\lambda_k^{2} + \lambda)^2\lambda_k^{-\beta}}\\
    &\leq \|\phi_*\|^2_{H_\rho^\beta}\sup_{x\in\R_{>0}} \frac{\lambda^2}{(x^{2} + \lambda)^2x^{-\beta}} \leq \lambda^{\beta/2}\|\phi_*\|^2_{H_\rho^\beta}.
\end{align*}
Here, we use the fact that $h(x)=(x^{2} + \lambda)^2x^{-\beta} $ over $\R_{>0}$ is minimized at $x=\sqrt{\beta\lambda/(4-\beta)}$ with value 
\begin{align*}
    h\left(\sqrt{\frac{\beta}{4-\beta}\lambda}\right) &= \lambda^{2-\beta/2}\left(\frac{4}{4-\beta}\right)^{2}\left(\frac{\beta}{4-\beta}\right)^{-\beta/2}\\
    &\geq \lambda^{2-\beta/2}\left(\frac{4}{4-\beta}\right)^{\beta/2}\left(\frac{\beta}{4-\beta}\right)^{-\beta/2} = \lambda^{2-\beta/2}\left(\frac{4}{\beta}\right)^{\beta/2}.
\end{align*}
Therefore,
\[
\frac{\lambda^2}{h(x)}\leq \lambda^{\beta/2}\left(\frac{\beta}{4}\right)^{\beta/2}\leq \lambda^{\beta/2}.
\]
When $\beta = 4$, we similarly obtain
\begin{align*}
\limsup_{d\to\infty}\|\lambda(\bLambda+\lambda\bLambda^{-1})^{-1}\bLambda^{-1}\btheta^d_*\|^2 & \leq \sum_{k=1}^\infty \lambda_k^{-4}\theta_k^{*2}\sup_{k\geq 1} \frac{\lambda^2}{(\lambda_k^{2} + \lambda)^2\lambda_k^{-4}}\\
    &\leq \|\phi_*\|^2_{H_\rho^4}\sup_{x\in\R_{>0}} \frac{\lambda^2}{(x^{2} + \lambda)^2x^{-4}} \leq \lambda^{2}\|\phi_*\|^2_{H_\rho^4}.
\end{align*}
\end{proof}

\begin{proof}[Proof of Lemma \ref{lem:var_err}]
Note that
\[
\bigg\|\big(\bLambda+\lambda\bLambda^{-1}\big)^{-1}\frac{1}{nJ}\bPhi^\top\bepsilon\bigg\|^2 = \sum_{k=1}^d \bigg(\frac{\frac{1}{nJ}\sum_{l=1}^n\sum_{j=1}^J R_{\psi_k}[u_l](x_j^l)\epsilon_{l,j}}{\lambda_k+\lambda\lambda_k^{-1}}\bigg)^2.
\]
Letting $d\to\infty$, we obtain
 \begin{align*}
        &\Ebracket{\sum_{k=1}^\infty \bigg(\frac{\frac{1}{nJ}\sum_{l=1}^n\sum_{j=1}^J R_{\psi_k}[u_l](x_j^l)\epsilon_{l,j}}{\lambda_k+\lambda\lambda_k^{-1}}\bigg)^2}=\sum_{k=1}^\infty\Ebracket{ \bigg(\frac{\frac{1}{nJ}\sum_{l=1}^n\sum_{j=1}^J R_{\psi_k}[u_l](x_j^l)\epsilon_{l,j}}{\lambda_k+\lambda\lambda_k^{-1}}\bigg)^2}\\
        =\,& \frac{\sigma^2}{n}\sum_{k=1}^\infty\frac{\Ebracket{\int R^2_{\psi_k}[u_l](x)\rho_X(dx)}}{(\lambda_k+\lambda\lambda_k^{-1})^2}=\frac{\sigma^2}{n}\sum_{k=1}^\infty \frac{\lambda_k}{(\lambda_k+\lambda\lambda_k^{-1})^2}.
    \end{align*}
    Under the assumption that $ak^{-2r}\leq\lambda_k\leq bk^{-2r}$ (or $ae^{-rk}\leq\lambda_k\leq be^{-rk}$), consider the function 
    \[
    h_1(x) = \frac{bx}{(ax+\lambda /(bx))^2} = \frac{b}{a^2}\frac{x^3}{(x^2+\lambda/(ab))^2},\ x>0.
    \]
    Setting $h_2(x):= h_1(x^{-2r})$ and $h_3(x):= h_1(\exp(-rx))$, we can further bound the summation by
    \[
    \sum_{k=1}^\infty \frac{\lambda_k}{(\lambda_k+\lambda\lambda_k^{-1})^2}\leq \sum_{k=1}^\infty h_i(k),\quad i\in\{2,3\},
    \]
    where $h_2$ corresponds to the polynomial spectral decay and $h_3$ corresponds to the exponential spectral decay. Now we consider the function $h_1$, whose derivative is
    \[
    h_1'(x) = \frac{b}{a^2}\frac{x^2(3\lambda/(ab)-x^2)}{(x^2+\lambda/(ab))^3}.
    \]
    It can be observed that $h_1$ is first increasing and then decreasing, attaining its maximum
    \[
    \sup_{x>0}h_1(x)=\frac{3\sqrt{3}}{16}\sqrt{\frac{b^3}{a^3 \lambda}} \text{ at }x=\sqrt{\frac{3\lambda}{ab}}.
    \]
    Therefore, $h_2$ and $h_3$ are non-negative unimodal functions on $(0,\infty)$. As a result,
    \begin{align*}
        \sum_{k=1}^\infty h_2(k)&\leq \sup_{x>0}h_2(x)+\int_0^{+\infty} h_2(x)dx
        = \sup_{x>0}h_1(x)+\int_0^{+\infty} h_2(x)dx\\
        &= \frac{3\sqrt{3}}{16}\sqrt{\frac{b^3}{a^3 \lambda}} + \frac{b}{a^2}\int_0^{+\infty}\frac{x^{-6r}\,dx}{(x^{-4r}+\lambda/(ab))^2}.
    \end{align*}
    Here, $\lambda^{-1/2}\leq \lambda^{-(2r+1)/(4r)}$ when $\lambda\leq 1$. Substituting $y:=(\lambda /(ab))^{1/(4r)}x$, we obtain
    \begin{align*}
        \int_0^{+\infty}\frac{x^{-6r}\,dx}{(x^{-4r}+\lambda/(ab))^2}&= \int_0^{+\infty}\frac{x^{2r}\,dx}{(1+\lambda x^{4r}/(ab))^2}
        =\int_0^{+\infty}\frac{y^{2r}\,dy}{(1+y^{4r})^2} \bigg(\frac{\lambda}{ab}\bigg)^{-\frac{2r+1}{4r}}.
    \end{align*}
    Finally,
    \[
    \int_0^{+\infty}\frac{y^{2r}\,dy}{(1+y^{4r})^2}\leq\int_0^1y^{2r}\,dy + \int_1^{+\infty} y^{-6r}\, dy = \frac{1}{2r+1}+\frac{1}{6r-1}\leq\frac{2}{3r}.
    \]
    Similarly,
    \begin{align*}
        \sum_{k=1}^\infty h_{3}(k)&\leq \frac{3\sqrt{3}}{16}\sqrt{\frac{b^3}{a^3 \lambda}} + \frac{b}{a^2}\int_0^{+\infty}\frac{e^{-3xr}\,dx}{(e^{-2xr}+\lambda/(ab))^2},
    \end{align*}
    where, by substituting $y=\sqrt{\lambda/(ab)}\,e^{xr}$, we have
    \begin{align*}
        \int_0^{+\infty}\frac{e^{-3xr}\,dx}{(e^{-2xr}+\lambda/(ab))^2} &= \int_0^{+\infty}\frac{e^{xr}\,dx}{(1+\lambda/(ab)e^{2xr})^2}\\
        &=\frac{1}{r}\sqrt{\frac{ab}{\lambda}}\int_{\sqrt{\lambda/(ab)}}^{+\infty}\frac{dy}{(1+y^2)^2}\leq \frac{\pi}{4r}\sqrt{\frac{ab}{\lambda}} < \frac{1}{r}\sqrt{\frac{ab}{\lambda}}.
    \end{align*}
\end{proof}

\begin{proof}[Proof of Lemma \ref{lem:nonlocal}]
    Define the $\calF_{ux}$-measurable linear operator $\mathcal{A}: L^2_\rho \to \R^{nJ}$ by $(\mathcal{A}\phi)_{l,j} := (nJ)^{-1/2} R_\phi[u_l](x_j^l)$. Under Assumption~\ref{assump:L_infty}, almost surely,
    \[
    \|\mathcal{A}\phi\|^2 = \frac{1}{nJ}\sum_{l=1}^n\sum_{j=1}^J R_\phi^2[u_l](x_j^l) \leq \kappa \|\phi\|_{L^2_\rho}^2 \quad \text{for all } \phi \in L^2_\rho,
    \]
    so $\mathcal{A}$ is bounded on $L^2_\rho$ with operator norm $\|\mathcal{A}\|_{\mathrm{op}} := \sup_{\|\phi\|_{L^2_\rho}=1}\|\mathcal{A}\phi\| \leq \sqrt{\kappa}$ almost surely.
    Let $r_d := \sum_{k=d+1}^\infty \delta_k \psi_k \in L^2_\rho$ denote the spectral tail of $\widehat{\phi}_\lambda - \phi_*$. Since $\innerp{\xi_{lj}, \psi_k}_{H_{\Gbar}} = R_{\psi_k}[u_l](x_j^l)$ and $\mathcal{A}$ is continuous on $L^2_\rho$, the series $v_{lj} = \sum_{k=d+1}^\infty \delta_k R_{\psi_k}[u_l](x_j^l)$ converges almost surely to $R_{r_d}[u_l](x_j^l)$, giving $(nJ)^{-1/2}\bv = \mathcal{A}r_d$. In the orthonormal basis $\{\psi_1,\dots,\psi_d\}$, the matrix $(nJ)^{-1/2}\bPhi$ represents the restriction of $\mathcal{A}$ to $\mathrm{span}\{\psi_1,\dots,\psi_d\} \subset L^2_\rho$, and hence
    \[
        \bigg\|\frac{1}{\sqrt{nJ}}\bPhi^\top\bigg\|
        = \bigg\|\frac{1}{\sqrt{nJ}}\bPhi\bigg\|
        \leq \|\mathcal{A}\|_{\mathrm{op}} \leq \sqrt{\kappa} \quad \text{a.s.}
    \]
    Moreover, since $\lambda_k + \lambda\lambda_k^{-1} \geq 2\sqrt{\lambda}$ for all $k \geq 1$, we have $\|(\bLambda+\lambda\bLambda^{-1})^{-1}\| \leq \frac{1}{2\sqrt{\lambda}}$. Combining these bounds yields
    \begin{align*}
        \bigg\|(\bLambda+\lambda\bLambda^{-1})^{-1}\frac{1}{nJ}\bPhi^\top \bv\bigg\|
        &\leq \|(\bLambda+\lambda\bLambda^{-1})^{-1}\| \bigg\|\frac{1}{\sqrt{nJ}}\bPhi^\top\bigg\| \|\mathcal{A}r_d\| \\
        &\leq \frac{\kappa}{2\sqrt{\lambda}}\|r_d\|_{L^2_\rho} \to 0 \quad \text{as } d\to\infty
    \end{align*}
    almost surely, because $\widehat{\phi}_\lambda - \phi_* \in L^2_\rho$.

    For the conditional expectation term, note that Lemma \ref{lem:naive} ensures $\Ebracket{\|\widehat{\phi}_\lambda - \phi_*\|_{L^2_\rho}^2 \mid \calF_{ux}} < \infty$ almost surely. Since $\|\mathcal{A}r_d\|^2 \leq \kappa\|r_d\|_{L^2_\rho}^2 \leq \kappa\|\widehat{\phi}_\lambda - \phi_*\|_{L^2_\rho}^2$ almost surely, the random vector $\bv = \sqrt{nJ}\,\mathcal{A}r_d$ is conditionally square-integrable given $\calF_{ux}$. Applying the same operator norm bounds together with conditional Jensen's inequality (componentwise on $\R^{nJ}$) yields
    \begin{align*}
        \bigg\|(\bLambda+\lambda\bLambda^{-1})^{-1}\frac{1}{nJ}\bPhi^\top \Ebracket{\bv\mid \calF_{ux}}\bigg\|^2
        &\leq \frac{\kappa}{4\lambda}\big\|\Ebracket{\mathcal{A}r_d\mid \calF_{ux}}\big\|^2 \\
        &\leq \frac{\kappa}{4\lambda}\Ebracket{\|\mathcal{A}r_d\|^2 \mid \calF_{ux}}
        \leq \frac{\kappa^2}{4\lambda}\Ebracket{\|r_d\|_{L^2_\rho}^2 \mid \calF_{ux}} \quad \text{a.s.}
    \end{align*}
    By Parseval's identity and the monotone convergence theorem for conditional expectations applied to the nonnegative partial sums, we have almost surely
    \[
        \sum_{k=1}^\infty \Ebracket{\delta_k^2 \mid \calF_{ux}}
        = \Ebracket{\sum_{k=1}^\infty \delta_k^2 \mid \calF_{ux}}
        = \Ebracket{\|\widehat{\phi}_\lambda - \phi_*\|_{L^2_\rho}^2 \mid \calF_{ux}} < \infty,
    \]
    and likewise $\Ebracket{\|r_d\|_{L^2_\rho}^2 \mid \calF_{ux}} = \sum_{k=d+1}^\infty \Ebracket{\delta_k^2 \mid \calF_{ux}}$ almost surely for every $d\geq 1$. Taking the countable intersection over $d\geq 1$, the right-hand side is almost surely the tail of a convergent series of nonnegative numbers and therefore converges to $0$ as $d\to\infty$, which completes the proof.
\end{proof}

\subsection{Matrix concentration inequality}
We first show the naive $L^2_\rho$-bound that is used on the complementary event.

\begin{proof}[Proof of Lemma \ref{lem:naive}]
    Recall that $\widehat{\phi}_\lambda$ achieves the minimum of the loss function; in particular,
    \[
    \frac{1}{nJ}\sum_{l=1}^n\sum_{j=1}^J(R_{\widehat{\phi}_\lambda}[u_l](x_j^l)-f_l(x_j^l))^2 + \lambda\|\widehat{\phi}_\lambda\|_{H_{\Gbar}}^2\leq \frac{1}{nJ}\sum_{l=1}^n\sum_{j=1}^J(R_{0}[u_l](x_j^l)-f_l(x_j^l))^2 + \lambda\|0\|_{H_{\Gbar}}^2.
    \]
    This implies that
    \begin{align*}
        \lambda\|\widehat{\phi}_\lambda\|_{H_{\Gbar}}^2 &\leq \frac{1}{nJ}\sum_{l=1}^n\sum_{j=1}^J(R_{\widehat{\phi}_\lambda}[u_l](x_j^l)-f_l(x_j^l))^2 + \lambda\|\widehat{\phi}_\lambda\|_{H_{\Gbar}}^2\\
        &\leq \frac{1}{nJ}\sum_{l=1}^n\sum_{j=1}^J (-f_l(x_j^l))^2 \\
        &=\frac{1}{nJ}\sum_{l=1}^n\sum_{j=1}^J(R_{\phi_*}^2[u_l](x_j^l) + 2R_{\phi_*}[u_l](x_j^l)\epsilon_{l,j}+\epsilon^2_{l,j}).
    \end{align*}
    Taking the conditional expectation given $\calF_{ux}$, we obtain
    \[
    \lambda\E[\|\widehat{\phi}_\lambda\|_{H_{\Gbar}}^2 \mid \calF_{ux}] \leq J\sigma^2 + \frac{1}{nJ}\sum_{l=1}^n\sum_{j=1}^J R_{\phi_*}^2[u_l](x_j^l)\leq  J\sigma^2 + \kappa\|\phi_*\|_{L^2_\rho}^2,
    \]
    where the second inequality is by Assumption \ref{assump:L_infty}. Then, by the triangle inequality, we obtain
    \begin{align*}
        \E[\|\widehat{\phi}_\lambda-\phi_*\|_{L_\rho^2}^2\mid \calF_{ux}]&\leq \E[(\|\widehat{\phi}_\lambda\|_{L_\rho^2}+\|\phi_*\|_{L_\rho^2})^2\mid \calF_{ux}]\\
        &\leq 2\lambda_1\E[\|\widehat{\phi}_\lambda\|_{H_\Gbar}^2\mid \calF_{ux}] + 2\|\phi_*\|_{L_\rho^2}^2\\
        &\leq 2\lambda_1(J\sigma^2 + \kappa\|\phi_*\|_{L^2_\rho}^2)/\lambda + 2\|\phi_*\|_{L_\rho^2}^2.
    \end{align*}
\end{proof}

In order to prove Lemma \ref{lem:concen}, we need the following intrinsic matrix Bernstein inequality, which is a special case of \cite[Theorem 7.3.1]{Tropp2015_intro}. Here, we deal with positive semi-definite (PSD) matrices and their partial order ``$\preceq$'', where for PSD matrices $\boldsymbol{A}$ and $\boldsymbol{B}$, $\boldsymbol{A}\preceq \boldsymbol{B}$ means that $\boldsymbol{B}-\boldsymbol{A}$ is also a PSD matrix. 

\begin{lemma}
    Let $\bxi_1,\bxi_2,\ldots,\bxi_n$ be i.i.d. random real symmetric matrices. Suppose $\E[\bxi_l] = \mathbf{0}$, $\|\bxi_l\|\leq C_1$ almost surely, and there exists a deterministic PSD matrix $\boldsymbol{V}$ such that 
    $ \sum_{l=1}^n \E[\bxi_l^2] \preceq \boldsymbol{V} $
    in the PSD order, with the $2$-norm $C_2:=\|\boldsymbol{V}\|$ and the intrinsic dimension $C_3:=\mathrm{Tr}(\boldsymbol{V})/\|\boldsymbol{V}\|$. Then for all $t>C_1/3+\sqrt{C_2}$,
    \[
    \P\bigg(\bigg\|\sum_{l=1}^n \bxi_l\bigg\|\geq t\bigg)\leq 8C_3\exp\bigg(-\frac{t^2/2}{C_1 t/3 + C_2}\bigg).
    \]
\end{lemma}

The following properties of PSD matrices and the PSD order are also needed.
\begin{lemma}
    Suppose $\boldsymbol{A}$ and $\boldsymbol{B}$ are $d$-by-$d$ real positive semi-definite matrices, and $\boldsymbol{C}$ is a real symmetric matrix.
    \begin{enumerate}
        \item $\boldsymbol{A}\preceq c\boldsymbol{A}$ if $c\geq 1$;
        \item $\boldsymbol{A}^2\preceq \|\boldsymbol{A}\|\boldsymbol{A}$;
        \item If $\boldsymbol{A}$ and $\boldsymbol{B}$ are random PSD matrices such that $\boldsymbol{A}\preceq \boldsymbol{B}$ almost surely, then $\E[\boldsymbol{A}]\preceq\E[\boldsymbol{B}]$;
        \item If $\boldsymbol{A}\preceq \boldsymbol{B}$ and $\boldsymbol{A}-\boldsymbol{C}$ is PSD, then $\boldsymbol{B}-\boldsymbol{C}$ is also PSD and $\boldsymbol{A}-\boldsymbol{C}\preceq \boldsymbol{B}-\boldsymbol{C}$.
    \end{enumerate}
\end{lemma}

\begin{proof}[Proof of Lemma~\ref{lem:concen}]
Let $\bxi_l = (\bPhi_{d,l}^\top\bPhi_{d,l}/J-\bLambda_d)/n$ be $d$-by-$d$ random matrices for $l=1,\ldots,n$. Here,
\begin{equation*}
    \boldsymbol{\Phi}_{d,l} := \begin{bmatrix}
        R_{\psi_1}[u_l](x_1^l) & \ldots & R_{\psi_d}[u_l](x_1^l)\\
        \vdots               &        & \vdots \\
        R_{\psi_1}[u_l](x_J^l) & \ldots & R_{\psi_d}[u_l](x_J^l)
    \end{bmatrix}\in\R^{J\times d}
\end{equation*}
is a submatrix of $\bPhi_d$. 
The random matrices $\bxi_l$ have mean $0$ and $\sum_{l=1}^n \bxi_l = \bPhi_{d}^\top\bPhi_{d}/(nJ)-\bLambda_d$. In addition, for any $\phi=\sum_{k=1}^d \theta_k\psi_k$ with $\btheta^d = (\theta_1,\ldots,\theta_d)^\top$, since
\[
\frac{1}{J}(\btheta^d)^\top \bPhi_{d,l}^\top\bPhi_{d,l}\btheta^d = \frac{1}{J}\|\bPhi_{d,l}\btheta^d\|^2 = \frac{1}{J}\sum_{j=1}^J R^2_\phi[u_l](x^l_j) \leq \kappa \|\phi\|^2_{L_\rho^2} = \kappa\|\btheta^d\|^2,
\]
the operator norm is controlled by $\|\bPhi_{d,l}^\top\bPhi_{d,l}/J\|\leq \kappa$. By the triangle inequality,
\[
\|\bxi_l\|\leq \|\bPhi_{d,l}^\top\bPhi_{d,l}\|/(nJ) + \|\bLambda_d\|/n\leq (\kappa + \lambda_1)/n.
\]
Also,
\begin{align*}
    n^2\E[\bxi_l^2] &= \E[(\bPhi_{d,l}^\top\bPhi_{d,l}/J-\bLambda_d)^2]
    = \E[(\bPhi_{d,l}^\top\bPhi_{d,l}/J)^2] - \bLambda_d^2\\
    &\preceq \E[\|\bPhi_{d,l}^\top\bPhi_{d,l}/J\|\bPhi_{d,l}^\top\bPhi_{d,l}/J] - \bLambda_d^2\\
    &\preceq \kappa  \E[\bPhi_{d,l}^\top\bPhi_{d,l}/J] - \bLambda_d^2\\
    &=\kappa \bLambda_d - \bLambda_d^2\preceq \kappa \bLambda_d.
\end{align*}
Let $\boldsymbol{V} = \kappa \bLambda_d/n$. Then $\mathrm{Tr}(\boldsymbol{V}) = \kappa\sum_{k=1}^d \lambda_k/n\leq \kappa \mathrm{Tr}(\LGbar)/n$, and $\|\boldsymbol{V}\| = \kappa\lambda_1/n$. Picking $t=\sqrt{\lambda}$ and recalling that $\sum_{l=1}^n \bxi_l = \bPhi_d^\top\bPhi_d/(nJ)-\bLambda_d$, we obtain, whenever $\sqrt{\lambda}>(\kappa+\lambda_1)/(3n)+\sqrt{\kappa\lambda_1/n}$,
\[
\P\bigg(\bigg\|\frac{1}{nJ}\bPhi_d^\top\bPhi_d-\bLambda_d\bigg\|\geq\sqrt{\lambda}\bigg) \leq 8\frac{\mathrm{Tr}(\LGbar)}{\lambda_1}\exp\bigg(-\frac{n\lambda/2}{\sqrt{\lambda}(\kappa+\lambda_1)/3+\kappa\lambda_1}\bigg).
\]
Note that $\bLambda_d$ is a diagonal matrix, and so is $\big(\bLambda_d+\lambda\bLambda_d^{-1}\big)^{-1}$, with diagonal entries $(\lambda_k+\lambda\lambda_k^{-1})^{-1}\leq 1/(2\sqrt{\lambda})$. Therefore, when 
$
\bigg(\frac{\kappa+\lambda_1}{3n}+\sqrt{\frac{\kappa\lambda_1}{n}}\bigg)^2<\lambda\leq 1,
$
we have
\begin{align*}
    \P(E_d)&\leq \P\bigg(\bigg\|\frac{1}{nJ}\bPhi_d^\top\bPhi_d-\bLambda_d\bigg\|\geq\sqrt{\lambda}\bigg)\\
    &\leq 8\frac{\mathrm{Tr}(\LGbar)}{\lambda_1}\exp\bigg(-\frac{n\lambda/2}{\sqrt{\lambda}(\kappa+\lambda_1)/3+\kappa\lambda_1}\bigg)\\
    &\leq  8\frac{\mathrm{Tr}(\LGbar)}{\lambda_1}\exp\big(-Cn\lambda\big),
\end{align*}
where $C=1/(2(\kappa+\lambda_1)/3+2\kappa\lambda_1)$. 
\end{proof}

%-----------------------------------------------
\section{Fourier inputs: assumptions and numerical spectra}\label{app:B}
We show that Example \ref{example:IntOpt} satisfies Assumptions \ref{assump:trace} and \ref{assump:L_infty} for properly chosen Fourier coefficients $\{A_n, B_n\}_{n\ge 1}$. Consequently, the divide-and-conquer estimator \eqref{eq:DC_est} for this example achieves the optimal minimax rates established in \cite{ZWL25} and \Cref{thm:rate_1phi*}.

In Example~\ref{example:IntOpt}, we have $\calS = \calX = [0,1]$ and $g[u](x,s) = u(x-s)$. Consider the random Fourier series
\[
u(y) = \sum_{n=1}^\infty \bigl(A_n\cos(2\pi n y) + B_n\sin(2\pi n y)\bigr),
\]
where $\{A_n, B_n\}_{n\ge 1}$ are independent zero-mean random variables satisfying $\E[A_n^2] = \E[B_n^2] = \sigma_n^2$ and $|A_n|, |B_n| \le M\sigma_n$ almost surely for some constants $M>0$ and $\sigma_n\ge 0$ with $0 < \sum_{n=1}^\infty \sigma_n^2 < +\infty$. Using the fact that $\Ebracket{A_n B_n}=0$, we obtain for all $x\in\calX$ and $s,s'\in\calS$,
\begin{align*}
    \Ebracket{g[u](x,s)g[u](x,s')}
    &= \Ebracket{u(x-s)u(x-s')} \\
    &= \sum_{n=1}^\infty \sigma_n^2 \bigl(\cos(2\pi n(x-s))\cos(2\pi n(x-s')) \\
    &\qquad\qquad\qquad+ \sin(2\pi n(x-s))\sin(2\pi n(x-s'))\bigr) \\
    &= \sum_{n=1}^\infty \sigma_n^2 \cos(2\pi n(s-s')).
\end{align*}
Since the right-hand side is independent of $x$, integrating against $\rho_X$ (whether $\rho_X$ is discrete, absolutely continuous, or otherwise) gives
\[
G(s,s') = \Ebracket{\int_{\calX} g[u](x,s)g[u](x,s')\,\rho_X(dx)} = \sum_{n=1}^\infty \sigma_n^2 \cos(2\pi n(s-s')).
\]
In particular, $G(s,s) = \sum_{n=1}^\infty \sigma_n^2$ is a positive constant, so the normalization constant in \eqref{eq:exp_measure} is $Z = \sum_{n=1}^\infty \sigma_n^2 < +\infty$ and $\dot\rho(s) \equiv 1$ on $[0,1]$. Hence, the exploration measure $\rho$ is the Lebesgue measure on $[0,1]$, and the automatic reproducing kernel is
\begin{align*}
    \Gbar(s,s') = G(s,s')
    &= \sum_{n=1}^\infty \sigma_n^2 \cos(2\pi n(s-s')) \\
    &= \sum_{n=1}^\infty \frac{\sigma_n^2}{2}\Bigl(\sqrt{2}\cos(2\pi n s)\sqrt{2}\cos(2\pi n s') + \sqrt{2}\sin(2\pi n s)\sqrt{2}\sin(2\pi n s')\Bigr).
\end{align*}

Because $\{\sqrt{2}\cos(2\pi n s), \sqrt{2}\sin(2\pi n s)\}_{n\ge 1}$ forms an orthonormal system in $L^2_\rho([0,1]) = L^2([0,1])$, these functions are the orthonormal eigenfunctions of $\LGbar$ associated with the positive eigenvalues (for $\sigma_n>0$)
\[
\lambda_{2n-1} = \lambda_{2n} = \frac{\sigma_n^2}{2}, \quad n \ge 1.
\]
Moreover, $\mathrm{Tr}(\LGbar) = \sum_{k=1}^\infty \lambda_k = \sum_{n=1}^\infty \sigma_n^2 < +\infty$, so $\LGbar$ is of trace class. If $\sigma_n \asymp n^{-r}$ with $r > 1/2$, then $\lambda_{2n-1} = \lambda_{2n} \asymp n^{-2r}$ and hence $\lambda_k \asymp k^{-2r}$, which satisfies the polynomial spectral decay \ref{assum:polydecay}. Similarly, if $\sigma_n \asymp \exp(-rn)$ with $r > 0$, then $\lambda_{2n-1} = \lambda_{2n} \asymp \exp(-2rn)$ and hence $\lambda_k \asymp \exp(-rk)$, which satisfies the exponential spectral decay \ref{assum:expdecay}. Thus, Assumption~\ref{assump:trace} is verified.

Next, for any $\phi \in L^2_\rho([0,1])$ and $x_j \in [0,1]$, applying the Cauchy--Schwarz inequality, the $1$-periodicity of $u$, and Parseval's identity yields
\begin{align*}
    R_\phi^2[u](x_j)
    &= \left(\int_0^1 \phi(s)u(x_j-s)\,ds\right)^2
    \le \left(\int_0^1 \phi^2(s)\,ds\right)\left(\int_0^1 u^2(x_j-s)\,ds\right) \\
    &= \|\phi\|_{L^2_\rho}^2 \int_0^1 u^2(y)\,dy
    = \|\phi\|_{L^2_\rho}^2 \cdot \frac{1}{2}\sum_{n=1}^\infty (A_n^2 + B_n^2)
    \le M^2\left(\sum_{n=1}^\infty \sigma_n^2\right) \|\phi\|_{L^2_\rho}^2.
\end{align*}
Averaging over $j=1,\dots,J$ shows that Assumption~\ref{assump:L_infty} holds with $\kappa = M^2\sum_{n=1}^\infty \sigma_n^2 < +\infty$.

Next, we examine the spectral properties of the three operators in \cref{sec:numer-setup}. 
\paragraph*{Integral operator on the numerical grid.}
For the integral operator with the inputs in \eqref{eq:num-inputs}, the scaled coefficients $i^{-1}A_{ki}$ and $i^{-1}B_{ki}$ have second moment $i^{-2}/3$, so that $G(s,s')=\sum_{i=1}^{31}\frac{i^{-2}}{3}\cos(2\pi i(s-s'))$, the exploration measure is uniform, and the eigenfunctions of $\LGbar$ are $\sqrt2\cos(2\pi i s)$ and $\sqrt2\sin(2\pi i s)$ with eigenvalues $\lambda_{2i-1}=\lambda_{2i}=i^{-2}/6$, $i=1,\dots,31$. These are also the eigenpairs of the discretized model, since the sampled trigonometric functions remain orthogonal on the mesh. Thus the finite model has $62$ positive eigenvalues with the $i^{-2}$ profile corresponding to $r=1$.

\paragraph*{Nonlocal operator on the numerical grid.}
For the nonlocal operator,
\[
 g[u_k](x,s)=\sum_{i=1}^{31} \frac{2}{i}(\cos(2\pi is)-1)(A_{ki}\cos(2\pi i x)+B_{ki}\sin(2\pi i x)) .
\]
The raw observation directions are spanned by the $31$ features $\{\cos(2\pi i s)-1\}_{i\le31}$; the exploration density is nonuniform (it vanishes at $s=1$), and the positive eigenvalues of $\LGbar$, computed numerically, decrease from $2.24$ to $4.5\times10^{-4}$ approximately as $k^{-2.5}$ over the resolved range.

\paragraph*{Aggregation operator on the numerical grid.}
Write $\eta=(4\sum_{i=1}^{31}i^{-1})^{-1}$, so that $u_k=1+\eta v_k$. The antisymmetric difference is
\[
 u_k(x-s)-u_k(x+s)
 =2\eta\sum_{i=1}^{31}\frac{A_{ki}\sin(2\pi ix)-B_{ki}\cos(2\pi ix)}{i}\sin(2\pi is).
\]
Since $g[u_k](x,s)=\partial_x\{u_k(x)[u_k(x-s)-u_k(x+s)]\}$, differentiation in $x$ leaves the $s$-dependence in the span of the $31$ sine functions. These are the raw observation directions, before normalization by the exploration density. The leading term in $\eta$ is
\[
 g[u_k](x,s)
 =4\pi\eta\sum_{i=1}^{31}\bigl(A_{ki}\cos(2\pi ix)+B_{ki}\sin(2\pi ix)\bigr)\sin(2\pi is)+O(\eta^2).
\]
The factor $2\pi i$ introduced by differentiation cancels the input amplitude $i^{-1}$. Moreover, at each fixed $x$, the independence, zero means and variances $1/3$ of $A_{ki}$ and $B_{ki}$ give
\[
 \Var\bigl(A_{ki}\cos(2\pi ix)+B_{ki}\sin(2\pi ix)\bigr)
 =\frac{\cos^2(2\pi ix)+\sin^2(2\pi ix)}{3}=\frac13.
\]
Multiplication by $4\pi\eta$ therefore gives the same leading coefficient variance $(4\pi\eta)^2/3$ for every mode $i$, and different modes are uncorrelated. Hence, the leading spectrum is  nearly flat. 

Furthermore, the exploration density is nearly constant and after normalization, the numerical evaluation of the normal operator gives $31$ positive eigenvalues in $[0.097,0.103]$ for both observation grids.

\paragraph{Declaration of AI assistance}

During the preparation of this work, the authors used generative AI tools to assist with numerical experiments and language polishing. The authors reviewed and edited the AI-generated content as needed and take full responsibility for the content of this work.

\bibliographystyle{plain}
\bibliography{ref_kernel_methods,ref_regularization25_03,ref_FeiLU2505}

\end{document}